\documentclass[12pt,twoside]{article}

\usepackage[hmargin=0.56in,vmargin=0.56in]{geometry}
\usepackage{fancyhdr}
\usepackage{graphicx}
\usepackage{amssymb}
\usepackage{amsmath}
\usepackage{amsfonts}
\usepackage{amsthm}
\usepackage{mathrsfs}
\usepackage{mathtools}
\usepackage{bm}
\usepackage{color}
\usepackage{setspace}
\usepackage{exscale}
\usepackage{relsize}
\usepackage{epstopdf}
\usepackage{float}
\usepackage{cite}
\usepackage{nicefrac}
\usepackage{setspace}
\usepackage{algorithm,algorithmic}
\usepackage{tikz}
\usetikzlibrary{positioning}
\usepackage{xcolor}
\usepackage{rotating}
\usepackage{enumerate}
\usepackage{authblk}
\usepackage{hyperref}  
\usepackage[T1]{fontenc}

\usepackage{textcomp}
\usepackage[title]{appendix}

\usepackage{cleveref}
\usetikzlibrary{calc, arrows.meta}
\usetikzlibrary{patterns}

\usepackage{booktabs,multirow} 
\usepackage{array} 
\usepackage{paralist} 
\usepackage{verbatim} 
\usepackage{subfigure} 

\usepackage[normalem]{ulem}

\newcommand{\dx}{\Delta x} 
\newcommand{\dt}{\Delta t} 
\newcommand{\U}{\bm U} 
\newcommand{\E}{\bm E} 
\newcommand{\F}{\bm F} 
\newcommand{\K}{\bm K} 
\newcommand{\R}{\bm R} 

\newcommand{\B}{\bm B} 

\newcommand{\eps}{\varepsilon}
\newcommand{\hf}{\frac{1}{2}}

\newcommand{\jph}{{j+\frac{1}{2}}}
\newcommand{\jmh}{{j-\frac{1}{2}}}

\newcommand{\blue}[1]{\textcolor{blue}{#1}}

\newcommand{\red}[1]{\textcolor{red}{#1}}

\def\softd{{\leavevmode\setbox1=\hbox{d}%
          \hbox to 1.05\wd1{d\kern-0.4ex{\char039}\hss}}}

\newcommand\eref[1]{(\ref{#1})}

\newcommand*\xbar[1]{%
  \hbox{%
    \vbox{%
      \hrule height 0.5pt 
      \kern0.4ex
      \hbox{%
        \kern-0.05em
        \ensuremath{#1}%
        \kern-0.00em
      }%
    }%
  }%
}

\newtheorem{remark}{Remark}

\newtheorem{theorem}{Theorem}

\numberwithin{theorem}{section}
\numberwithin{equation}{section}
\numberwithin{remark}{section}
\numberwithin{figure}{section}
\numberwithin{table}{section}
\numberwithin{lemma}{section}

\graphicspath{{Figures/}}

\title{Well-Balanced Low-Dissipation Path-Conservative Central-Upwind Schemes for the Saint-Venant System of Shallow Water Equations}

\author{Qingcheng Fu\footnote{Department of Mathematics, Southern University of Science and Technology, Shenzhen, 518055, China;
12431005@mail.sustech.edu.cn}, ~Alexander Kurganov\footnote{Department of Mathematics and Shenzhen International Center for Mathematics,
Southern University of Science and Technology, Shenzhen, 518055, China; alexander@sustech.edu.cn}, and Ruixiao Xin\footnote{Department of
Mathematics, Southern University of Science and Technology, Shenzhen, 518055, China; 12331009@mail.sustech.edu.cn}}

\date{}

\begin{document}

\maketitle

\begin{abstract}
We develop well-balanced (WB) low-dissipation (LD) path-conservative central-upwind (PCCU) schemes for the one-dimensional Saint-Venant
system over possibly discontinuous bottom topography. Our new schemes are based on the flux globalization based WB PCCU schemes introduced
in [{\sc Y. Cao, A. Kurganov, Y. Liu, and R. Xin}, J. Sci. Comput., 92 (2022), Paper No. 69]. We first discover several drawbacks of the WB
PCCU schemes and then use the approach introduced in [{\sc A. Kurganov and R. Xin}, J. Sci. Comput., 96 (2023), Paper No. 56] to introduce
the WB LD PCCU schemes, which overcome the discussed drawbacks. Unlike the WB PCCU schemes, the proposed WB LD PCCU ones can properly
handle transcritical flows over both continuous and discontinuous bottom topographies. We also improve the quadrature of the geometric
source terms to guarantee that it vanishes over the flat parts of the bottom topography. We prove that the first-order WB LD PCCU scheme is
WB, preserves positive water depths under a proper CFL condition, and reduces to the original central-upwind scheme over a flat bottom. We
then construct a second-order finite-volume and a fifth-order finite-difference alternative weighted essentially non-oscillatory (A-WENO)
extensions of the proposed first-order WB LD PCCU scheme. In both extensions, a new limiting procedure guarantees that the Bernoulli
equation used to recover the water depth from the reconstructed equilibrium variables admits a positive solution. We test the proposed
second- and fifth-order schemes on a series of numerical examples to demonstrate their advantages over the corresponding second- and
fifth-order WB PCCU schemes.
\end{abstract}



\section{Introduction}
This paper focuses on the development of well-balanced (WB) schemes for the one-dimensional (1-D) Saint-Venant system of shallow water
equations (SWEs). This system can be expressed as the system of balance laws
\begin{equation}
\U_t+\F(\U)_x=B(\U)\U_x
\label{1.1}
\end{equation}
with
\begin{equation}
\U=\begin{pmatrix}h\\q\\Z\end{pmatrix},\quad\F(\U)=\begin{pmatrix}q\\\frac{q^2}{h}+\frac{g}{2} h^2\\0\end{pmatrix},\quad
B(\U)=\begin{pmatrix}0&0&0\\0&0&-gh\\0&0&0\end{pmatrix},
\label{1.2}
\end{equation}
where $t$ denotes the time, $x$ is the spatial variable, $g$ is the constant gravitational acceleration, $h(x,t)$ represents the water
depth, $u(x,t)$ is the fluid velocity, $q(x,t):=h(x,t)u(x,t)$ is the discharge, and $Z(x)$ is the bottom topography.

It is well-known that solutions of \eref{1.1}--\eref{1.2} may develop nonsmooth structures such as shocks and rarefaction waves, even when
the initial data are smooth. This leads to a major difficulty for numerical methods, requiring them to be both highly accurate in smooth
areas and able to capture sharp, complex structures in nonsmooth regions without spurious oscillations.

An additional difficulty is related to the presence of nonconservative products $B(\U)\U_x$ in \eref{1.1}, which prevents the weak solutions
from being understood in the sense of distributions. As explained in \cite{Maso1995DefinitionAW}, discontinuous solutions should instead be
understood as Borel measures, which naturally leads to path-conservative (PC) numerical discretizations; see, e.g.,
\cite{CKLX202292,Castro2019Path,KLX2023,CASTRO2017131,CAFGGMMOP,Pares2006Numerical} and references therein.

The SWEs admit nontrivial steady states, at which flux gradients are exactly balanced by source terms. Specifically, smooth equilibria
satisfy  
\begin{equation}
\F(\U)_x-B(\U)\U_x=M(\U)\bm{{\cal E}}(\U)_x=\bm0,
\label{1.3}
\end{equation}
where the matrix $M(\U)$ and the equilibrium variables $\bm{{\cal E}}(\U)$ are defined as 
\begin{equation}
M(\bm U):=\begin{pmatrix}1&0&0\\u&h&0\\0&0&1\end{pmatrix},\quad\bm{{\cal E}}:=\begin{pmatrix}q\\E\\0\end{pmatrix},\quad
E:=\frac{q^2}{2h^2}+g(h+Z).
\label{1.4}
\end{equation}
When $h>0$, $M$ is invertible and thus $\bm{{\cal E}}\equiv{\rm\bf Const}$ at smooth equilibria. When the velocity vanishes, the steady states
reduce to the ``lake-at-rest'' ones, 
\begin{equation*}
q=0,\quad w:=h+Z={\rm Const}.
\end{equation*}
Designing WB numerical methods, which are capable of exactly preserving the above steady states and robustly resolving their small
perturbations on coarse meshes, is both challenging and crucial for reliable simulations. In contrast, non-well-balanced schemes may
generate spurious waves from truncation error; their amplitudes can exceed those of the physical perturbations unless a prohibitively fine
mesh is employed.

Over the past several decades, a large number of WB numerical schemes for the SWEs have been developed; see, e.g.,
\cite{AbgLiu,ABBKP,BM2024,CTR,CKLX202292,CK201614,xing2005high,WANG2022483,CP20,NXS200729,K201827,KP200705,KL200236,CCHKW201980,CKLLW202290}
and references therein. In this paper, we restrict our consideration to central-upwind (CU) schemes. These schemes were introduced in
\cite{MR1756766,Kurganov2001Semi} as Riemann-problem-solver-free methods for general hyperbolic system of conservation laws, and later
extended to the system of balance laws; see \cite{K201827} and reference therein. The WB CU schemes for the SWEs were first introduced in
\cite{KL200236,KP200705}. These schemes are capable of preserving  ``lake-at-rest'' steady states only. Their construction typically
consists of three main ingredients: (i) a continuous piecewise linear reconstruction of the bottom topography, (ii) a continuous piecewise
polynomial reconstruction of suitable equilibrium variables $q$ and $w$, and (iii) a WB discretization of the source terms. Subsequently, WB
CU schemes capable of preserving moving-water steady states were proposed in \cite{CK201614}. To preserve moving-water equilibria, an
additional key step is needed: (iv) the point values of $h$ have to be recovered from the reconstructed point values of the equilibrium
variables $q$ and $E$---this requires solving nonlinear Bernoulli equations.

More recently, a class of flux-globalization based WB CU schemes for various shallow water models was developed in
\cite{CCHKW201980,CKLLW202290}, where the SWEs \eref{1.1}--\eref{1.2} were rewritten in a quasi-conservative form
\begin{equation}
\bm U_t+\bm K(\bm U)_x=\bm0,\quad\bm K(\bm U)=\bm F(\bm U)-\bm R(\bm U),\quad\bm R(\bm U)=
\int\limits_{\widehat x}^xB(\bm U(\xi,t))\bm U_\xi(\xi,t)\,{\rm d}\xi.
\label{1.6}
\end{equation}
When the bottom topography is discontinuous, the global term $\R(\U)$ is also discontinuous as it involves the integration of the
nonconservative products, which requires a special treatment. This was done in \cite{CKLX202292,KLX2023} using the path-conservative
integration, which is based on the same technique used in \cite{Castro2019Path} to derive path-conservative CU (PCCU) schemes. As a result,
the flux-globalization based WB PCCU scheme from \cite{CKLX202292,KLX2023} is able to exactly preserve even a wider class of steady states,
including certain discontinuous ones.

Although the WB PCCU scheme introduced in \cite{CKLX202292} has been successfully tested on a variety of numerical examples, it has several
limitations discussed in details in \S\ref{sec3} below. First, its discretization of the geometric source term may produce nonzero
contributions even over a flat bottom, which can be of order ${\cal O}(1)$ near shocks. Second, the Bernoulli equations used to recover the
water depth $h$ from the reconstructed equilibrium variables $q$ and $E$ may have no positive solution. We note that this difficulty is
common to many WB schemes, which are based on the reconstruction of equilibrium variables. Third, the modification of numerical diffusion
used to enforce the WB property may fail to achieve this goal, or it may lead to insufficient dissipation in transcritical regimes, where
identical or nearly identical values of equilibrium variables can correspond to significantly different values of the water depth. This may
result in preservation of nonphysical steady states.

To overcome these limitations, we develop a new WB low-dissipation PCCU (LD PCCU) scheme for the SWEs within the low-dissipation CU (LDCU)
framework. The LDCU schemes were originally introduced in \cite{chu2024new,kurganov2023new} for the Euler equations of gas dynamics. As
every CU scheme, fully discrete LDCU schemes are constructed by evolving the solution from the current time level to the new one by
integrating of the studied hyperbolic system over the carefully selected space-time control volumes and then projecting the evolved solution
back onto the original (uniform) computational grid. In the LDCU schemes, the projection step is carried out using a subcell approach, in
which the evolved cell averages are first realized by constant pieces each of which is then replaced with two constant pieces over the two
nonoverlapping parts of the corresponding cell. This introduces several degrees of freedom that can be used to achieve desired properties of
the resulting scheme. For the compressible Euler equations, these degrees of freedom are used to reduce numerical dissipation near contact
waves. In this work, we use the available degrees of freedom to ensure the WB property and to properly handle transcritical data. We begin
by constructing a first-order WB LD PCCU scheme. The proposed scheme has several advantages. First, it retains sufficient numerical
dissipation in transcritical regimes, thereby avoiding the preservation of the aforementioned nonphysical steady states. Second, the new
scheme relies on the improved quadrature of the geometric source term so that its discrete contribution vanishes over flat parts of the
bottom topography, even in the presence of shocks. We prove that the proposed first-order scheme is WB and it reduces to the original CU
scheme over flat parts of the bottom topography. Moreover, we prove that under a suitable CFL condition, the scheme preserves the positivity
of the water depth. We then extend the proposed first-order scheme to second and fifth orders of accuracy within the finite-volume (FV) and
finite-difference (FD) alternative WENO (A-WENO) frameworks, respectively. In both extensions, we introduce a new limiter to guarantee the
existence of a positive solution of the Bernoulli equation used to recover the water depth $h$ from the reconstructed equilibrium variables
$q$ and $E$. In addition, the aforementioned degrees of freedom allow to enforce the WB property without solving additional Bernoulli
equations, which had to be solved in the WB PCCU schemes introduced in \cite{CKLX202292}.

The rest of the paper is organized as follows. In \S\ref{sec2}, we briefly review the WB PCCU schemes. In \S\ref{sec3}, we discuss their
drawbacks. In \S\ref{sec4}, we briefly review the LDCU schemes. In \S\ref{sec5}, we develop the first-order WB LD PCCU schemes and discuss
its key properties. In \S\ref{sec6}, we extend the proposed schemes to second and fifth orders of accuracy. Finally, in \S\ref{sec7}, we
test the proposed second- and fifth-order schemes on a series of numerical examples to demonstrate their accuracy, robustness, and
advantages over the WB PCCU schemes from \cite{CKLX202292} and \cite{CKX202587}.
    
\section{Flux Globalization Based WB PCCU Schemes: Brief Overview} \label{sec2}
In this section, we briefly describe the second-order flux globalization based WB PCCU scheme from \cite{CKLX202292} for
\eref{1.1}--\eref{1.2}.

First, we cover the computational domain with $N$ nonoverlapping cells $C_j=\big(x_\jmh,x_\jph\big)$ for $j=1,\dots,N$, centered at
$x_j=\big(x_\jmh+x_\jph\big)/2$. For simplicity, we assume that $x_\jph-x_\jmh\equiv\dx$, $\forall j$. We also assume that at a certain time
$t$ the computed cell averages of $\bm U$,
\begin{equation*}
\xbar{\bm U}_j(t)\approx\frac{1}{\dx}\int\limits_{C_j}\bm U(x,t)\,{\rm d}x,
\end{equation*}
are available. They are evolved in time by solving the following system of time-dependent ODEs:
\begin{equation}
\frac{{\rm d}}{{\rm d}t}\xbar{\bm U}_j=-\frac{\bm{{\cal K}}_\jph-\bm{{\cal K}}_\jmh}{\dx},
\label{2.1}
\end{equation}
where $\bm{{\cal K}}_\jph$ are CU numerical fluxes, defined by
\begin{equation}
\bm{{\cal K}}_\jph=\frac{a_\jph^+\bm K_\jph^--a_\jph^-\bm K_\jph^+}{a_\jph^+-a_\jph^-}+\frac{a_\jph^+a_\jph^-}{a_\jph^+-a_\jph^-}
\left(\widehat{\bm U}_\jph^+-\widehat{\bm U}_\jph^-\right).
\label{2.2}
\end{equation}
Notice that the indexed terms in \eref{2.1}--\eref{2.2} are time dependent, but we omit this dependence as well as the time-dependence of
other indexed quantities below for the sake of brevity.

In \eref{2.2}, $a^\pm_\jph$ are one-sided local speeds of propagation, which can be estimated using the largest and smallest eigenvalues of
the matrix $\frac{\partial\bm F}{\partial\bm U}-B(\bm U)$. For example, one can take 
\begin{equation}
\begin{aligned}
&a_\jph^+=\max\Big\{u^+_\jph+\sqrt{gh^+_\jph},u^-_\jph+\sqrt{gh^-_\jph},\eps\Big\},\\
&a_\jph^-=\min\Big\{u^+_\jph-\sqrt{gh^+_\jph},u^-_\jph-\sqrt{gh^-_\jph},-\eps\Big\},
\end{aligned}
\label{2.4}
\end{equation}
where $\eps$ is a very small positive number taken to be $10^{-16}$ in all of the numerical experiments reported in \S\ref{sec7}. In
\eref{2.4}, $u^\pm_\jph=q^\pm_\jph/h^\pm_\jph$ and the values of $h^\pm_\jph$ are given by \eref{2.9} and $q^\pm_\jph$ are obtained using a
piecewise polynomial reconstruction, which can be generically discontinuous at the cell interfaces $x=x_\jph$. As mentioned in the
Introduction, the reconstruction should be performed in the equilibrium variables $\bm{{\cal E}}$ defined in \eref{1.4} to enforce a WB
property of the resulting method. To this end, we first compute $\bm{{\cal E}}_j=\bm{{\cal E}}(\bm U_j)$ and then evaluate the slopes
$(\bm{{\cal E}}_x)_j$ using a nonlinear limiter, for instance, the generalized minmod one (see
\cite{Sweby1984,NESSYAHU1990408,LieNoelle2003}), which gives
\begin{equation}
(\bm{{\cal E}}_x)_j={\rm minmod}\left(\theta\frac{\bm{{\cal E}}_{j+1}-\bm{{\cal E}}_j}{\dx},\,
\frac{\bm{{\cal E}}_{j+1}-\bm{{\cal E}}_{j-1}}{2\dx},\,\theta\frac{\bm{{\cal E}}_j-\bm{{\cal E}}_{j-1}}{\dx}\right),\quad\theta\in[1,2],
\label{2.5}
\end{equation}
where the minmod function, defined by
\begin{equation}
{\rm minmod}(c_1,c_2,\ldots)=\left\{\begin{aligned}&\min(c_1,c_2,\ldots)&&\mbox{if}~c_i>0,~\forall i,\\
&\max(c_1,c_2,\ldots)&&\mbox{if}~c_i<0,~\forall i,\\&0&&\mbox{otherwise},\end{aligned}\right.
\label{2.6}
\end{equation}
is applied in a component-wise way, and the parameter $\theta$ controls the nature of the resulting piecewise polynomial reconstruction 
\begin{equation}
\widetilde{\bm{{\cal E}}}(x)=\bm{{\cal E}}_j+(\bm{{\cal E}}_x)_j(x-x_j),\quad x\in C_j:
\label{2.7}
\end{equation}
larger values of $\theta$ yield sharper, but more oscillatory piecewise linear functions \eref{2.7}. Equipped with \eref{2.5}--\eref{2.7},
we evaluate the left- and right-sided values of $\bm{{\cal E}}$ at $x=x_\jph$ which are given by
\begin{equation}
\bm{{\cal E}}_\jph^-=\bm{{\cal E}}_j+\frac{\dx}{2}(\bm{{\cal E}}_x)_j,\quad
\bm{{\cal E}}_\jph^+=\bm{{\cal E}}_{j+1}-\frac{\dx}{2}(\bm{{\cal E}}_x)_{j+1}.
\label{2.8}
\end{equation}
In addition, we obtain $Z^\pm_\jph$ using the same generalized minmod limiter and recover the values $h^\pm_\jph$ by solving the following
two cubic (Bernoulli) equations:
\begin{equation}
E_\jph^-=\frac{\big(q_\jph^-\big)^2}{2\big(h_\jph^-\big)^2}+g\big(h^-_\jph+Z^-_\jph\big)\quad\mbox{and}\quad
E_\jph^+=\frac{\big(q_\jph^+\big)^2}{2\big(h_\jph^+\big)^2}+g\big(h^+_\jph+Z^+_\jph\big).
\label{2.9}
\end{equation}

Next, the one-sided values $\bm K^\pm_\jph$ in \eref{2.2} are given by
\begin{equation*}
\bm K_\jph^\pm=\F\big(\bm U_\jph^\pm\big)-\bm R_\jph^\pm,
\end{equation*}
where the global terms $\bm R^\pm_\jph$ are computed using a path-conservative integration. We first set $\widehat x=x_\hf$ in \eref{1.6},
hence $\bm R^-_\jmh=\bm0$, and then we recursively evaluate 
\begin{equation}
\bm R_\jph^+=\bm R_\jph^-+\bm B_{\bm\Psi,\jph},~j=0,\dots,N\quad\mbox{and}\quad\bm R_\jph^-=\bm R_\jmh^++\bm B_j,~j=1,\dots,N.
\label{2.10}
\end{equation}
The term $\bm B_j\approx\int_{C_j}B(\bm U)\bm U_x\,{\rm d}x$ represents the contribution of nonconservative product term within the cell
$C_j$ and is approximated by a quadrature rule. The term
$\bm B_{\bm\Psi,\jph}\approx\int_0^1B\big(\bm\Psi_\jph(s)\big)\bm\Psi'_\jph(s)\,{\rm d}s$ is the contribution of the nonconservative term
across the cell interface $x=x_\jph$. Here, $\bm\Psi_\jph(s):=\bm\Psi\big(s;\bm U_\jph^-,\bm U_\jph^+\big)$ is a sufficiently smooth path
connecting the left and right states at $x=x_\jph$:
$$
\bm\Psi:[0,1]\times\mathbb R^3\times\mathbb R^3\to\mathbb R^3,\quad\bm\Psi\big(0;\bm U_\jph^-,\bm U_\jph^+\big)=
\bm U_\jph^-,\quad\bm\Psi\big(1;\bm U_\jph^-,\bm U_\jph^+\big)=\bm U_\jph^+.
$$
In \cite{CKLX202292}, the path was constructed in a WB manner by linearly connecting the equilibrium variables:
\begin{equation}
\bm{{\cal E}}_\jph(s)=\bm{{\cal E}}_\jph^-+s\big(\bm{{\cal E}}_\jph^+-\bm{{\cal E}}_\jph^-\big),\quad s\in[0,1] .
\label{2.10a}
\end{equation}
According to \cite{CKLX202292}, the terms $\bm B_j=(0,B_j,0)^\top$ and $\bm B_{\bm\Psi,\jph}=\big(0,B_{\bm\Psi,\jph},0\big)^\top$ are
approximated in a WB manner by using the relations in \eref{1.3}--\eref{1.4}:
\begin{equation}
\begin{aligned}
B_j&=F^{(2)}\big(\bm U^-_\jph\big)-F^{(2)}\big(\bm U^+_\jmh\big)\\
&-\hf\left[\big(u^+_\jmh+u^-_\jph\big)\big(q^-_\jph-q^+_\jmh\big)+\big(h^+_\jmh+h^-_\jph\big)\big(E^-_\jph-E^+_\jmh\big)\right],\\[0.8ex]
B_{\bm\Psi,\jph}&=F^{(2)}\big(\bm U^+_\jph\big)-F^{(2)}\big(\bm U^-_\jph\big)\\
&-\hf\left[\big(u^-_\jph+u^+_\jph\big)\big(q^+_\jph-q^-_\jph\big)+\big(h^-_\jph+h^+_\jph\big)\big(E^+_\jph-E^-_\jph\big)\right],
\end{aligned}
\label{2.11}
\end{equation}	
where $F^{(2)}$ is the second component of the flux $\bm F$.

Finally, the terms $\widehat{\bm U}_\jph^\pm$ in \eref{2.2} represent a different second-order approximation of the point values of $\bm U$
at $x=x_\jph$: $\widehat q^{\,\pm}_\jph=q^\pm_\jph$, $\widehat Z_\jph=\big(Z^-_\jph+Z^+_\jph\big)/2$, and $\widehat h^\pm_\jph$ are obtained
by solving the modified cubic equations 
\begin{equation}
\begin{aligned}
E_\jph^-=\frac{\big(q_\jph^-\big)^2}{2\big(\widehat h_\jph^-\big)^2}+g\big(\widehat h^-_\jph+\widehat Z_\jph\big)\quad\mbox{and}\quad
E_\jph^+=\frac{\big(q_\jph^+\big)^2}{2\big(\widehat h_\jph^+\big)^2}+g\big(\widehat h^+_\jph+\widehat Z_\jph\big);
\end{aligned}
\label{2.12}
\end{equation}
compare with \eref{2.9}. We need to use these values in the last term on the RHS of \eref{2.2} to ensure that when the discrete data are at
steady state, that is, if $\bm{{\cal E}}^-_\jph=\bm{{\cal E}}^+_\jph$, then $\widehat{\bm U}^-_\jph=\widehat{\bm U}^+_\jph$ and the last
term on the RHS of \eref{2.2} will vanish so that the resulting scheme is WB.

\section{Drawbacks of the WB PCCU Schemes from \S\ref{sec2}}\label{sec3}
Though the WB PCCU scheme described in \S\ref{sec2} has been successfully tested in \cite{CKLX202292} on a number of numerical examples, the
scheme has several drawbacks. First, it cannot accurately treat the case of a flat bottom topography. To illustrate this, we take the local
data with $Z^+_\jmh=Z^-_\jph=Z^+_\jph$ and then evaluate $B_j$ and $B_{\bm\Psi,\jph}$ terms given by \eref{2.11}. This results in
\begin{equation*}
B_j=\frac{1}{4}\big(h^-_\jph-h^+_\jmh\big)\big(u^-_\jph-u^+_\jmh\big)^2\quad\mbox{and}\quad
B_{\bm\Psi,\jph}=\frac{1}{4}\big(h^+_\jph-h^-_\jph\big)\big(u^+_\jph-u^-_\jph\big)^2,
\end{equation*}
which are not, in general, equal to zero. Moreover, these values of $B_j$ and $B_{\bm\Psi,\jph}$ may be of size ${\cal O}(1)$ in the
vicinities of shock waves.

The second drawback is related to the fact that the cubic equations \eref{2.9} may not have any positive solutions. This drawback, however,
is a common issue with many WB schemes, which are based on the reconstruction of the equilibrium variables $q$ and $E$.

The third drawback is the major one and it is related to the way the numerical diffusion is reduced in the first component of the numerical
flux \eref{2.2}. Recall that this is done by replacing the difference $h^+_\jph-h^-_\jph$ with $\widehat h^+_\jph-\widehat h^-_\jph$ in the
last term on the RHS of \eref{2.2}. The key point is that the values $\widehat h^-_\jph$ and $\widehat h^+_\jph$ are constructed in such a
way that at the steady states, that is, when $E_\jph^+=E_\jph^-$ and $q_\jph^+=q_\jph^-$, the difference
$\widehat h^+_\jph-\widehat h^-_\jph$ is supposed to vanish. This helps enforce the WB property. However, even though the equations in
\eref{2.12}, which are used to evaluate $\widehat h^+_\jph$ and $\widehat h^-_\jph$, are identical at steady states, they may have two
different positive solutions and additional criteria used to select one of these solutions may result in
$\widehat h^+_\jph\ne\widehat h^-_\jph$ at steady states. On the other hand, enforcing $\widehat h^+_\jph=\widehat h^-_\jph$ at steady
states may lead to the lack of numerical diffusion in the transcritical case, at which $E_\jph^-$ may be very close or even equal to
$E_\jph^+$, but the corresponding values of $h$ are not expected to be equal or even close to each other. This possibility was illustrated
in \cite[Example 6.4]{BM2024}, in which the gravitational acceleration was set to $g=9.81$ and the following Riemann initial data were
considered:
\begin{equation}
\bm U(x,0)=\begin{cases}(1,1,0)^\top&\mbox{if }x<0.5,\\(0.2545853624828563,1,0.01)^\top&\mbox{otherwise}.\end{cases}
\label{3.1}
\end{equation}
One can verify that for this initial setting $\bm{{\cal E}}(x,0)={\rm\bf Const}$, but this steady state is not a unique solution, and the
physically relevant solution contains nonstationary shock and rarefaction waves. 

In the rest of the paper, we will introduce our novel approach to overcome these drawbacks. The new method will be based on the LDCU
schemes, which we will briefly overview in the next section.

\section{Low-Dissipation Central-Upwind Schemes: A Brief Overview}\label{sec4}
Let us consider a general $d\times d$ hyperbolic system of conservation laws
\begin{equation}
\U_t+\F(\U)_x=\bm0.
\label{4.1}
\end{equation}
We recall that semi-discrete CU schemes are derived from the fully discrete setting, in which the solution of \eref{4.1} is evolved in time
by integrating \eref{4.1} over the nonuniform control volumes (CVs), which are designed based on the local speeds of propagation, which
at time level $t=t^n$, can be estimated by
$$
a^{+,n}_\jph=\max\Big\{\lambda_{\max}\big(\bm U^{+,n}_\jph\big),\lambda_{\max}\big(\bm U^{-,n}_\jph\big),\eps\Big\}\quad
a^{-,n}_\jph=\min\Big\{\lambda_{\min}\big(\bm U^{+,n}_\jph\big),\lambda_{\min}\big(\bm U^{-,n}_\jph\big),-\eps\Big\},
$$
where $\lambda_{\min}(\bm U)$ and $\lambda_{\max}(\bm U)$ denote the smallest and largest eigenvalues of the Jacobian
$\frac{\partial\bm F}{\partial\bm U}(\bm U)$, and $\bm U^{\pm,n}_\jph$ are the point values of $\bm U$, reconstructed at time $t=t^n$ at the
cell interface $x=x_\jph$.

At time level $t=t^n$, we introduce the ``smooth'' and ``nonsmooth'' CVs
\begin{equation*}
\big(x^n_{\jmh,r},x^n_{\jph,\ell}\big)\times(t^n,t^{n+1})\quad\mbox{and}\quad\big(x^n_{\jph,\ell},x^n_{\jph,r}\big)\times(t^n,t^{n+1}),
\end{equation*}
where $t^{n+1}=t^n+\dt^n$, $x^n_{\jph,\ell}:=x_\jph+a^{-,n}_\jph\dt^n$, $x^n_{\jph,r}:=x_\jph+a^{+,n}_\jph\dt^n$, and $\dt^n$ is a time step
determined by the CFL condition with the CFL number smaller than $0.5$, which guarantees that $x^n_{\jmh,r}<x^n_{\jph,\ell}$, for all $j$.

After the evolution (see \cite{kurganov2023new} for details), we obtain an intermediate solution at time $t=t^{n+1}$ over the ``smooth'' and
``nonsmooth'' CVs, which we denote by $\,\xbar{\bm U}^{\,\rm int}_j$ and $\,\xbar{\bm U}^{\,\rm int}_\jph$, respectively. To complete the
construction of fully discrete CU schemes, these intermediate data are to be projected back onto the original uniform mesh. To this end, we
first reconstruct an interpolant
\begin{equation}
\widetilde{\bm U}^{\,\rm int}(x)=\sum_j\left\{\,\xbar{\bm U}^{\,\rm int,L}_\jph{\cal X}_{[x^n_{\jph,\ell},\,x^n_\jph]}+
\,\xbar{\bm U}^{\,\rm int,R}_\jph{\cal X}_{[x^n_\jph,\,x^n_{\jph,r}]}+
\,\xbar{\bm U}^{\,\rm int}_j{\cal X}_{[x^n_{\jmh,r},\,x^n_{\jph,\ell}]}\right\},
\label{4.2}
\end{equation}
where ${\cal X}$ is a characteristic function. It should be pointed out that this reconstruction, used in \cite{kurganov2023new}, is
expected to very accurately approximate stationary contact waves. We then evaluate
\begin{equation*}
\xbar{\bm U}^{\,n+1}_j=\frac{1}{\dx}\int\limits_{C_j}\widetilde{\bm U}^{\,\rm int}(x)\,{\rm d}x=\,\xbar{\bm U}^{\rm\,int}_j+
\frac{\dt^n}{\dx}\Big[a^{+,n}_\jmh\big(\,\xbar{\bm U}^{\,\rm int,R}_\jmh-\,\xbar{\bm U}^{\,\rm int}_j\big)+
a^{-,n}_\jph\big(\,\xbar{\bm U}^{\,\rm int}_j-\,\xbar{\bm U}^{\,\rm int,L}_\jph\big)\Big].
\end{equation*}
To obtain the semi-discrete LDCU scheme, one has to evaluate $\lim_{\dt^n\to0}\frac{\xbar{\bm U}^{\,n+1}_j-\,\xbar{\bm U}^{\,n}_j}{\dt^n}$,
and this leads to the semi-discretization
\begin{equation*}
\frac{{\rm d}}{{\rm d}t}\,\xbar{\bm U}_j=-\frac{\bm{{\cal F}}^{\rm LD}_\jph-\bm{{\cal F}}^{\rm LD}_\jmh}{\dx},
\end{equation*}
with the LDCU numerical flux 
\begin{equation*}
\bm{{\cal F}}^{\rm LD}_\jph=\frac{a_\jph^{+,n}\bm F_\jph^--a_\jph^{-,n}\bm F_\jph^+}{a_\jph^{+,n}-a_\jph^{-,n}}+
\frac{a_\jph^{+,n}a_\jph^{-,n}}{a_\jph^{+,n}-a_\jph^{-,n}}\left(\bm U_\jph^+-\bm U_\jph^-\right)+\delta\U_\jph, 
\end{equation*}
containing the ``built-in'' anti-diffusion term $\delta\U_\jph$, which depends on the way $\,\xbar{\bm U}^{\,\rm int,L}_\jph$ and
$\,\xbar{\bm U}^{\,\rm int,R}_\jph$ were selected in \eref{4.2}.

First, these quantities must satisfy the local conservation requirements, which read as
\begin{equation*}
a^{+,n}_\jph\,\xbar{\bm U}^{\,\rm int,R}_\jph-a^{-,n}_\jph\,\xbar{\bm U}^{\,\rm int,L}_\jph=
\big(a^{+,n}_\jph-a^{-,n}_\jph\big)\,\xbar{\bm U}^{\,\rm int}_\jph,
\end{equation*}
and then $d$ degrees of freedom will be left. They can be used to enforce the desired properties of the resulting semi-discrete LDCU
schemes. For example, when the LDCU scheme for the Euler equation of gas dynamics was derived in \cite{kurganov2023new}, the continuity of
the velocity and pressure along with the sharpness of the jump in the density was enforced to make the projection step to be very accurate
at stationary contact waves. In the next two sections, we will discuss details on how these degrees of freedom can be used when the LDCU
schemes are developed for the Saint-Venant system.
 
\section{First-Order WB LD PCCU Schemes}\label{sec5}
We begin with the first-order version of our novel WB scheme and then extend it to higher order of accuracy to increase the resolution.
Notice that for first-order schemes, no piecewise polynomial reconstruction has to be performed so that the one-sided cell interface values
are $q_\jmh^+=q_\jph^-=\,\xbar q_j$, $E_\jmh^+=E_\jph^-=E_j$, $Z_\jmh^+=Z_\jph^-=Z_j$, and the contribution of nonconservative product term
within the cell $C_j$ is $B_j=0$. 

\subsection{Nonconservative Product Terms}\label{sec51}
The first-order version of the paths in \eref{2.10a}  
\begin{equation}
q_\jph(s)=\,\xbar q_j+s(\,\xbar q_{j+1}-\,\xbar q_j),~~E_\jph(s)=E_j+s(E_{j+1}-E_j),~~Z_\jph(s)=Z_j+s(Z_{j+1}-Z_j),\quad s\in[0,1].
\label{5.1}
\end{equation}
Therefore, the contribution of nonconservative product term across the cell interface $x=x_\jph$ is
\begin{equation}
B_{\bm\Psi,\jph}=F^{(2)}(\,\xbar{\U}_{j+1})-F^{(2)}(\,\xbar{\U}_j)-\hf\left[\left(u_j+u_{j+1}\right)
\left(\,\xbar q_{j+1}-\,\xbar q_j\right)+\left(\,\xbar h_j+\,\xbar h_{j+1}\right)\left(E_{j+1}-E_j\right)\right].
\label{5.2}
\end{equation}
Recall that $B_{\bm\Psi,\jph}$ is supposed to approximate a path integral
$$
-\int\limits^1_0gh_\jph(s)Z_\jph'(s)\,{\rm d}s\stackrel{\eref{5.1}}{=}-g(Z_{j+1}-Z_j)\int\limits^1_0h_\jph(s)\,{\rm d}s
$$
for a certain path $h_\jph(s)$. In principle, one can design nonlinear paths for $q$ and $E$, which will lead to an alternative version of
\eref{5.2} that will be WB and will also ensure that $B_{\bm\Psi,\jph}$ vanishes when $Z$ is flat. Constructing these paths analytically is
not a feasible task, and its accurate numerical approximation may be not only tedious, but also very computationally expensive.

Instead, we introduce the following two quantities:
\begin{equation}
B_{\min}:=-g\min\{\,\xbar h_j,\,\xbar h_{j+1}\}(Z_{j+1}-Z_j),\quad B_{\max}:=-g\max\{\,\xbar h_j,\,\xbar h_{j+1}\}(Z_{j+1}-Z_j).
\label{5.3}
\end{equation} 
and then a very simple modification of $B_{\bm\Psi,\jph}$:
\begin{equation}
B^{\,\rm new}_{\bm\Psi,\jph}=\left\{\begin{aligned}
&\max\{B_{\min},B_{\max}\}&&\mbox{if}~B_{\bm\Psi,\jph}>\max\{B_{\min},B_{\max}\},\\
&\min\{B_{\min},B_{\max}\}&&\mbox{if}~B_{\bm\Psi,\jph}<\min\{B_{\min},B_{\max}\},\\
&B_{\bm\Psi,\jph}&&\mbox{otherwise},
\end{aligned}\right.
\label{5.4}
\end{equation}	
which we will use to replace \eref{5.2}. It is easy to see that $B^{\,\rm new}_{\bm\Psi,\jph}=0$ when $Z_j=Z_{j+1}$. It is also instructive
to point out that the upper and lower bounds on $B^{\,\rm new}_{\bm\Psi,\jph}$ set in \eref{5.4} impose no restriction when the solution is
locally at either super- or sub-critical steady state, as stated in the following theorem.
\begin{theorem}\label{thm51}
Suppose that
\begin{equation}
\xbar q_j=\,\xbar q_{j+1},\quad E_j=E_{j+1},
\label{5.5}
\end{equation}
and $\sigma_j\sigma_{j+1}\ge0$, where
\begin{equation}
	\sigma_j:={\rm sign}(|{\rm Fr}_j|-1),\quad{\rm Fr}_j:=\frac{\,\xbar q_j}{\sqrt{g\,\xbar h_j^{\,3}}}
\label{5.6}
\end{equation}
with ${\rm Fr}_j$ being the discrete Froude numbers. Then, 
\begin{equation}
B_{\bm\Psi,\jph}\in\big[\min\{B_{\min},B_{\max}\},\max\{B_{\min},B_{\max}\}\big].
\label{5.7}
\end{equation}
\end{theorem}
\begin{proof}
We first consider a supercritical ($\sigma_j\ge0$ and $\sigma_{j+1}\ge0$) case with $Z_{j+1}>Z_j$. We notice that the paths in \eref{5.1}
reduce to
\begin{equation}
q_\jph(s)\equiv\,\xbar q_j,\quad E_\jph(s)\equiv E_j,\quad Z_\jph(s)=Z_j+s(Z_{j+1}-Z_j),\quad s\in[0,1],
\label{5.8}
\end{equation}
and the corresponding path for $h$ can be obtained by solving the following cubic equation:
$$
E_j=\frac{\,\xbar q_j^{\,2}}{2\big(h_\jph(s)\big)^2}+g\big(h_\jph(s)+Z_\jph(s)\big).
$$
Differentiating both sides of this equation with respect to $s$ and then solving for $h'_\jph(s)$ results in
\begin{equation}
h'_\jph(s)=-\frac{g\big(h_\jph(s)\big)^3}{g\big(h_\jph(s)\big)^3-\,\xbar q_j^{\,2}}Z'_\jph(s)\stackrel{\eref{5.8}}{=}
\frac{Z_{j+1}-Z_j}{{\rm Fr}_\jph^2(s)-1},\quad{\rm Fr}_\jph(s):=\frac{q_\jph(s)}{\sqrt{gh^3_\jph(s)}}.
\label{5.9f}
\end{equation}
In the supercritical case, we select a smaller of the two positive roots of the Bernoulli equation for each $s\in(0,1)$, so that
${\rm Fr}_\jph(s)>1$. Since $Z_{j+1}>Z_j$, it follows from \eref{5.9f} that $h'_\jph(s)>0$ for all $s\in(0,1)$. Consequently, $h_\jph(s)$ is
strictly increasing, and hence
\begin{equation*}
\xbar h_j=h_\jph(0)\le h_\jph(s)\le h_\jph(1)=\,\xbar h_{j+1},\quad s\in[0,1].
\end{equation*}

We then proceed with evaluating $B_{\bm\Psi,\jph}$ using \eref{5.2}, \eref{5.5}, and the fundamental theorem of Calculus, which results in
\begin{equation*}
\begin{aligned}
B_{\bm\Psi,\jph}&=F^{(2)}(\,\xbar{\bm U}_{j+1})-F^{(2)}(\,\xbar{\bm U}_j)\stackrel{\eref{5.8}}{=}
\int\limits^1_0\left[F^{(2)}(\bm U_\jph(s))'-u_\jph(s)q_\jph'(s)-h_\jph(s)E_\jph'(s)\right]{\rm d}s\\
&=-\int\limits^1_0gh_\jph(s)Z_\jph'(s)\,{\rm d}s,
\end{aligned}
\end{equation*}
which clearly satisfies \eref{5.7}.

The proof in the subcritical ($\sigma_j\le0$ and $\sigma_{j+1}\le0$) case with $Z_{j+1}>Z_j$ as well as the proofs in the super- and
subcritical cases, but with $Z_{j+1}<Z_j$ are similar and we omit them for the sake of brevity.
\end{proof}

\subsection{WB LD PCCU Numerical Fluxes}
In this section, we will introduce WB LD PCCU numerical fluxes as an alternative to \eref{2.2}. We will design them for schemes of any order
(not necessarily for the first-order scheme). The new fluxes read as
\begin{equation}
\bm{{\cal K}}_\jph=\frac{a_\jph^+\bm K_\jph^--a_\jph^-\bm K_\jph^+}{a_\jph^+-a_\jph^-}+\frac{a_\jph^+a_\jph^-}{a_\jph^+-a_\jph^-}
\left(\bm U_\jph^+-\bm U_\jph^-\right)+\delta\U_\jph, 
\label{5.9}
\end{equation}
and one of the goals in the development of the anti-diffusion term $\delta\U_{\jph}$ is to ensure that the numerical diffusion part in the
$h$-equation,
\begin{equation}
\frac{a_\jph^+a_\jph^-}{a_\jph^+-a_\jph^-}\left(h_\jph^+-h_\jph^-\right)+\delta h_\jph,
\label{5.10}
\end{equation}
vanishes at steady states. Notice that since $q_\jph^+-q_\jph^-\equiv0$ at steady states, it is not necessary to introduce $\delta q_\jph$
to ensure that the resulting scheme is WB. Also, since the bottom topography $Z$ is time-independent, we always take $\delta Z_\jph$ to
cancel the dissipation term so that the last component in the ODE system \eref{2.1}, \eref{5.9} reduces to $\frac{{\rm d}Z_j}{{\rm d}t}=0$,
which ensures that $\{Z_j\}$ remain time-independent.

In the rest of this section, we will introduce three different WB LD PCCU numerical fluxes.

\subsubsection{Enforcing a Sharp Jump in $h$} 
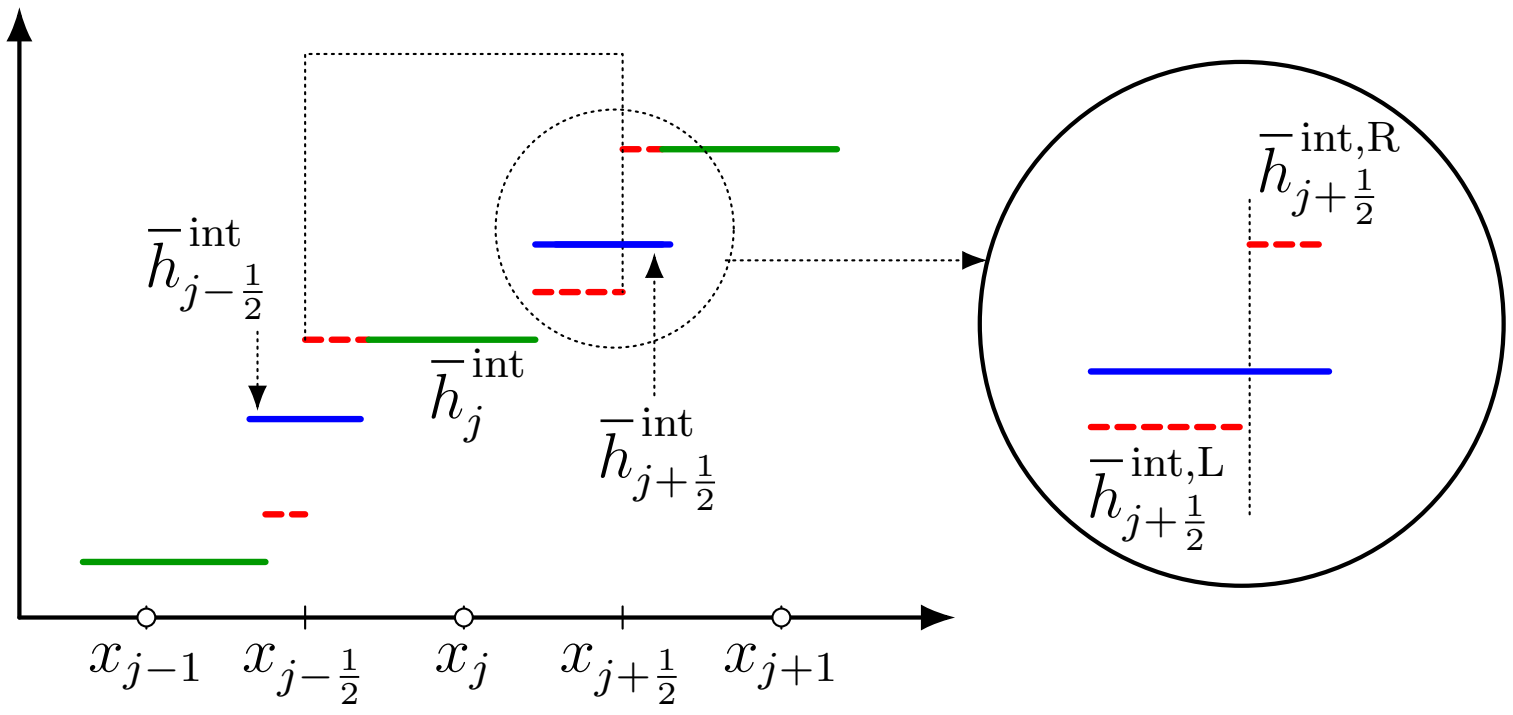
\begin{figure}[ht!]
\centering
\begin{tikzpicture}[line cap=round,line join=round,>=Latex,scale=1.05]
\draw[->,thick] (-0.8,0) -- (5.1,0);
\draw[->,thick] (-0.8,0) -- (-0.8,3.85);
\foreach \x/\lab in {
0/$x_{j-1}$,
1/$x_{j-\frac12}$,
2/$x_j$,
3/$x_{j+\frac12}$,
4/$x_{j+1}$
}
{
\draw (\x,0.07) -- (\x,-0.07);
\node[below] at (\x,-0.03) {\lab};
}
\foreach \x in {0,2,4}
{
\draw[fill=white] (\x,0) circle (1.6pt);
}
\draw[green!60!black,very thick] (-0.40,0.35) -- (0.75,0.35);
\draw[red,very thick,densely dashed] (0.75,0.65) -- (1.0,0.65);
\draw[red,very thick,densely dashed] (1.0,1.75) -- (1.4,1.75);
\draw[blue,very thick] (0.65,1.25) -- (1.35,1.25);
\draw[green!60!black,very thick] (1.4,1.75) -- (2.45,1.75);
\draw[red,very thick,densely dashed] (2.45,2.05) -- (3.0,2.05);
\draw[red,very thick,densely dashed]  (3.0,2.95) -- (3.25,2.95);
\draw[blue,very thick] (2.45,2.35) -- (3.25,2.35);
\draw[green!60!black,very thick] (3.25,2.95) -- (4.35,2.95);
\draw[densely dotted]
(1.0,1.75) -- (1.0,3.55) -- (3.0,3.55) -- (3.0,2.05);
\node at (0.4,2.2)
{$\xbar h^{\,\rm int}_\jmh$};
\draw[->,densely dotted]
(0.7,1.8) -- (0.7,1.3);
\node at (2.1,1.4)
{$\xbar h^{\,\rm int}_j$};
\node at (3.25,1.0)
{$\xbar h^{\,\rm int}_\jph$};
\draw[->,densely dotted]
(3.2,1.4) -- (3.2,2.3);
\draw[densely dotted] (2.95,2.45) circle (0.75);
\draw[blue,very thick] (2.58,2.35) -- (3.30,2.35);
\draw[thick] (6.9,1.85) circle (1.65);
\draw[densely dotted]
(6.95,0.65) -- (6.95,2.65);
\draw[red,very thick,densely dashed]  (5.95,1.2) -- (6.95,1.2);
\draw[red,very thick,densely dashed]  (6.95,2.35) -- (7.45,2.35);
\draw[blue,very thick] (5.95,1.55) -- (7.45,1.55);
\node[left] at (8.05,2.8)
{$\xbar h^{\,\rm int,R}_\jph$};
\node[left] at (6.95,0.75)
{$\xbar h^{\,\rm int,L}_\jph$};
\draw[->,densely dotted]
(3.65,2.25) -- (5.3,2.25);
\end{tikzpicture}
\caption{\sf Sketch of the projection step.}
\label{fig51}
\end{figure}

To design the first numerical flux, we proceed precisely as in \cite{kurganov2023new} and enforce the jump in $h$ to be as large as possible
but without introducing new local extrema (in \cite{kurganov2023new}, such jump was introduced in the density field for the Euler equation
of gas dynamics). We therefore use \eref{4.2} with
\begin{equation}
\xbar h^{\,\rm int, L}_\jph=\,\xbar h^{\,\rm int}_\jph+\frac{\delta h^{\rm int}_\jph}{a^{-,n}_\jph},\quad
\xbar h^{\,\rm int, R}_\jph=\,\xbar h^{\,\rm int}_\jph+\frac{\delta h^{\rm int}_\jph}{a^{+,n}_\jph},
\label{5.11}
\end{equation}
where
\begin{equation*}
\delta h^{\rm int}_\jph={\rm minmod}\Big(a_\jph^{+,n}\big(\,\xbar h_{j+1}^{\,\rm int}-\,\xbar h^{\,\rm int}_\jph\big),
-a_\jph^{-,n}\big(\,\xbar h^{\,\rm int}_\jph-\,\xbar h_j^{\,\rm int}\big)\Big).
\end{equation*}
This is schematically depicted in Figure \ref{fig51}. 

We then pass to the semi-discrete limit (see \cite{kurganov2023new} for details), which results in the following ``built-in'' anti-diffusion
term: 
\begin{equation}
\delta\U_\jph=(\delta h_\jph,0,0)^\top
\label{5.12}
\end{equation}
with
\begin{equation}
\delta h_\jph={\rm minmod}\Big(a_\jph^+\big(h^+_\jph-h^*_\jph\big),-a_\jph^-\big(h^*_\jph-h_\jph^-\big)\Big),
\label{5.13}
\end{equation}
where
\begin{equation}
h_\jph^*=\frac{a_\jph^+h_\jph^+-a_\jph^-h_\jph^--\big(q_\jph^+-q_\jph^-\big)}{a_\jph^+-a_\jph^-}.
\label{5.14}
\end{equation}

It is easy to show that at steady states, that is, when $q_\jph^+=q_\jph^-$ and $E_\jph^+=E_\jph^-$, the numerical diffusion term
\eref{5.10} vanishes. However, this WB LD PCCU numerical flux suffers from the same drawback as the original WB PCCU flux \eref{2.2},
namely, it preserves not only physically relevant (sub/super-critical) steady states, but also some nonphysical (transcritical) ones.

\subsubsection{Enforcing Continuity of $q$ and $E$}
We now introduce the second WB LD PCCU numerical flux. To this end, we use the two available degrees of freedom to enforce the continuity of
$q$ and $E$ across the cell interfaces by setting
\begin{align}
&\xbar q^{\,\rm int,L}_\jph=\,\xbar q^{\,\rm int,R}_\jph=\,\xbar q^{\,\rm int}_\jph,\label{5.15}\\
&E^{\rm int,L}_\jph:=\frac{\big(\,\xbar q^{\,\rm int,L}_\jph\big)^2}{2\big(\,\xbar h^{\,\rm int,L}_\jph\big)^2}+
g\big(\,\xbar h^{\,\rm int,L}_\jph+Z^-_\jph\big)=\frac{\big(\,\xbar q^{\rm int,R}_\jph\big)^2}{2\big(\,\xbar h^{\,\rm int,R}_\jph\big)^2}+
g\big(\,\xbar h^{\,\rm int,R}_\jph+Z^+_\jph\big)=:E^{\rm int,R}_\jph.\label{5.16}
\end{align}  
Note that \eref{5.15} implies $\delta q_\jph\equiv0$. To obtain $\delta h_\jph$, we go through the fully discrete setting \eref{5.16},
substitute \eref{5.11} and \eref{5.15} into there, and arrive at the following quintic equation equation for $\delta h^{\rm int}_\jph$:
\begin{equation}
\frac{\big(\,\xbar q^{\,\rm int}_\jph\big)^2}{2\Bigg(\,\xbar h^{\,\rm int}_\jph+\dfrac{\delta h^{\rm int}_\jph}{a^{-,n}_\jph}\Bigg)^2}+
g\Bigg(\,\xbar h^{\,\rm int}_\jph+\frac{\delta h^{\rm int}_\jph}{a^{-,n}_\jph}+Z^-_\jph\Bigg)=
\frac{\big(\,\xbar q^{\,\rm int}_\jph\big)^2}{2\Bigg(\,\xbar h^{\,\rm int}_\jph+\dfrac{\delta h^{\rm int}_\jph}{a^{+,n}_\jph}\Bigg)^2}+
g\Bigg(\,\xbar h^{\,\rm int}_\jph+\frac{\delta h^{\rm int}_\jph}{a^{+,n}_\jph}+Z^+_\jph\Bigg).
\label{5.17}
\end{equation}
Once this equation is solved, one needs to pass to a semi-discrete limit and obtain $\delta h_\jph$, which can be used in \eref{5.12}.
However, it is impossible to solve \eref{5.17} analytically, its numerical solution is quite cumbersome as it may have multiple solutions,
which makes it hard to set up a good initial guess, and, what is even more important, physically relevant solution of \eref{5.17} may not
exist. This makes the second WB LD PCCU numerical flux impractical.

At the same time, it is desirable to make the reconstruction \eref{4.2} to have the values $\,\xbar{\bm U}^{\,\rm int,L}_\jph$ and
$\,\xbar{\bm U}^{\,\rm int,R}_\jph$, which minimize the quantity $\big|E^{\rm int,R}_\jph-E^{\rm int,L}_\jph\big|$ in the sense
explained below.

\subsubsection{Maximizing a Jump in $h$ while Minimizing a Jump in $E$}\label{sec523}
We now introduce a robust and computationally inexpensive way of determining $\delta h_\jph$. To prevent the resulting scheme from
preserving nonphysical transcritical steady states, we introduce the critical state across the cell interfaces
$h^{\,\rm cr}_\jph=\big(\big(\,\xbar q^{\,\rm int}_\jph\big)^2/g\big)^{\frac{1}{3}}$, and enforce 
\begin{equation}
\big(\,\xbar h^{\,\rm int,L}_\jph-h^{\rm cr}_\jph\big)\big(\,\xbar h^{\,\rm int,R}_\jph-h^{\rm cr}_\jph\big)\ge0,
\label{5.18}
\end{equation}
which, together with \eref{5.15}, ensures that either both left $\big(\,\xbar h^{\,\rm int,L}_\jph,\,\xbar q^{\,\rm int,L}_\jph\big)$ and
right $\big(\,\xbar h^{\,\rm int,R}_\jph,\,\xbar q^{\,\rm int,R}_\jph\big)$ intermediate states are supercritical (if the state
$\,\xbar{\bm U}^{\,\rm int}_\jph$ is supercritical), or they both are subcritical (if the state $\,\xbar{\bm U}^{\,\rm int}_\jph$ is
subcritical).

To achieve this goal while still maximizing the jumps in $h$, we proceed as follows. We first denote by
\begin{equation}
\begin{aligned}
&S^{\,\rm int,R}_\jph:=a^{+,n}_\jph\big(\,\xbar h^{\,\rm int}_{j+1}-\,\xbar h^{\,\rm int}_\jph\big),&&
S^{\,\rm int,L}_\jph:=-a^{-,n}_\jph\big(\,\xbar h^{\,\rm int}_\jph-\,\xbar h^{\,\rm int}_j\big),\\
&\widehat S^{\,\rm int,R}_\jph:=a^{+,n}_\jph\big(h^{\,\rm cr}_\jph-\,\xbar h^{\,\rm int}_\jph\big),&&
\widehat S^{\,\rm int,L}_\jph:=-a^{-,n}_\jph\big(\,\xbar h^{\,\rm int}_\jph-h^{\,\rm cr}_\jph\big),
\end{aligned}
\label{5.19}
\end{equation}
and then select the pair $\big(\,\xbar h^{\,\rm int,L}_\jph,\,\xbar h^{\,\rm int,R}_\jph\big)$ from the following three options.

\smallskip
\noindent
($1$) To make a jump in $h$ large, we would like to push the value $\,\xbar h^{\,\rm int,L}_\jph$ all way to $\,\xbar h^{\,\rm int}_j$, but
this may violate \eref{5.18}. We will then consider the following two possible cases:
\begin{itemize}
\item[(1a)] If $\big(\,\xbar h^{\,\rm int}_j-\,\xbar h^{\,\rm int}_\jph\big)\big(h^{\rm cr}_\jph-\,\xbar h^{\,\rm int}_\jph\big)>0$, then we
compute $\delta h^{\rm int}_\jph={\rm minmod}\big(S^{\,\rm int,L}_\jph,\widehat S^{\,\rm int,L}_\jph\big)$ and set
\begin{equation}
\xbar h^{\,1,\rm int, L}_\jph=\,\xbar h^{\,\rm int}_\jph+\frac{\delta h^{\rm int}_\jph}{a^{-,n}_\jph},\quad
\,\xbar h^{\,1,\rm int, R}_\jph=\,\xbar h^{\,\rm int}_\jph+\frac{\delta h^{\rm int}_\jph}{a^{+,n}_\jph}.
\label{5.20}
\end{equation}
This case is illustrated in Figure \ref{fig52}, where the left panel corresponds to the situation in which
${\delta h}^{\rm int}_\jph=S^{\,\rm int,L}_\jph$, while the right panel corresponds to the situation in which
${\delta h}^{\rm int}_\jph=\widehat S^{\,\rm int,L}_\jph$.
\begin{figure}[ht!]
\centering
\begin{minipage}{0.45\textwidth}
\centering
\resizebox{0.9\textwidth}{!}{
\begin{tikzpicture}[line cap=round,line join=round,scale=1.1]
\path[use as bounding box] (-4.3,-0.35) rectangle (4.3,4.7);
\def\xL{-4}
\def\xR{4}
\def\xI{0}          
\def\yBase{0}
\def\yStar{2.2}
\def\yCR{4.25}       
\def\xLeft{-0.95}   
\def\xRight{1.25}
\def\ygreen{3.85}
\def\yBot{1.44}
\draw[very thick] (\xL,\yBase) -- (\xR,\yBase);
\node[below] at (\xI,\yBase)
{$x_\jph$};
\draw[very thick,dashed]
(\xI,\yBase) -- (\xI,4.45);
\draw[green!60!black,very thick]
(-3.2,\ygreen) -- (-0.95,\ygreen);
\node[left] at (-3.2,\ygreen)
{$\red{\xbar h^{\,\rm int,L}_\jph}=\,\xbar h^{\,\rm int}_j$};
\draw[very thick]
(\xLeft,\yCR) -- (\xRight,\yCR);
\node[right] at (\xRight,\yCR)
{$h^{\rm cr}_\jph$};
\fill[  
blue!15,
pattern=north east lines,
pattern color=blue
]       
(\xLeft,\yStar) rectangle (\xI,\ygreen);
\draw[blue, very thick]
(\xLeft,\yStar) rectangle (\xI,\ygreen);
\fill[red] (\xLeft,\ygreen) circle (2pt);
\fill[  
blue!15,
pattern=north east lines,
pattern color=blue
]       
(\xI,1.254) rectangle (\xRight,\yStar);
\draw[blue, very thick]
(\xI,{(\ygreen-\yStar)*(-\xLeft)/\xRight} ) rectangle (\xRight,\yStar);
\node[red,right] at (\xRight,{(\ygreen-\yStar)*(-\xLeft)/\xRight})
{$\xbar h^{\,\rm int,R}_\jph$};
(\xI,{(\ygreen-\yStar)*(-\xLeft)/\xRight} ) rectangle (\xRight,\yStar);
\fill[red] (\xRight,{(\ygreen-\yStar)*(-\xLeft)/\xRight}) circle (2pt);
\draw[blue,very thick]
(\xLeft,\yStar) -- (\xRight,\yStar);
\node[left] at (\xLeft,\yStar)
{$\blue{\xbar h^{\,\rm int}_\jph}$};
\end{tikzpicture}
}
\end{minipage}
\begin{minipage}{0.45\textwidth}
\centering
\resizebox{0.9\textwidth}{!}{
\begin{tikzpicture}[line cap=round,line join=round,scale=1.1]
\path[use as bounding box] (-4.3,-0.35) rectangle (4.3,4.7);
\def\xL{-4}
\def\xR{4}
\def\xI{0}          
\def\yBase{0}
\def\yStar{2.2}     
\def\yCR{3.2}       
\def\xLeft{-0.95}   
\def\xRight{1.25}   
\def\ygreen{3.85}
\def\yBot{1.44}
\draw[very thick] (\xL,\yBase) -- (\xR,\yBase);
\node[below] at (\xI,\yBase)
{$x_\jph$};
\draw[very thick,dashed]
(\xI,\yBase) -- (\xI,4.45);
\draw[green!60!black,very thick]
(-3.2,\ygreen) -- (-0.95,\ygreen);
\node[left] at (-3.2,\ygreen)
{$\xbar h^{\,\rm int}_j$};
\draw[very thick]
(\xLeft,\yCR) -- (\xRight,\yCR);
\fill[  
blue!15,
pattern=north east lines,
pattern color=blue
]       
(\xLeft,\yStar) rectangle (\xI,\yCR);
\draw[blue, very thick]
(\xLeft,\yStar) rectangle (\xI,\yCR);
\node[above left] at (\xLeft,2.9)
{$\red{\xbar h^{\,\rm int,L}_\jph}=h^{\rm cr}_\jph$};
\fill[red] (\xLeft,\yCR) circle (2pt);
\fill[  
blue!15,
pattern=north east lines,
pattern color=blue
]       
(\xI,{\yStar-(\yCR-\yStar)*(-\xLeft)/\xRight} ) rectangle (\xRight,\yStar);
\draw[blue, very thick]
(\xI,{\yStar-(\yCR-\yStar)*(-\xLeft)/\xRight} ) rectangle (\xRight,\yStar);
\node[red,right] at (\xRight,{\yStar-(\yCR-\yStar)*(-\xLeft)/\xRight})
{$\xbar h^{\,\rm int,R}_\jph$};
(\xI,{\yStar-(\yCR-\yStar)*(-\xLeft)/\xRight} ) rectangle (\xRight,\yStar);
\fill[red] (\xRight,{\yStar-(\yCR-\yStar)*(-\xLeft)/\xRight}) circle (2pt);
\draw[blue,very thick]
(\xLeft,\yStar) -- (\xRight,\yStar);
\node[left] at (\xLeft,\yStar)
{$\blue{\xbar h^{\,\rm int}_\jph}$};
\end{tikzpicture}
}
\end{minipage}
\caption{\sf Piecewise constant reconstruction in $\big(x_{\jph,\ell}^n,x_{\jph,r}^n\big)$ at the projection step in Case (1a).
\label{fig52}}
\end{figure}
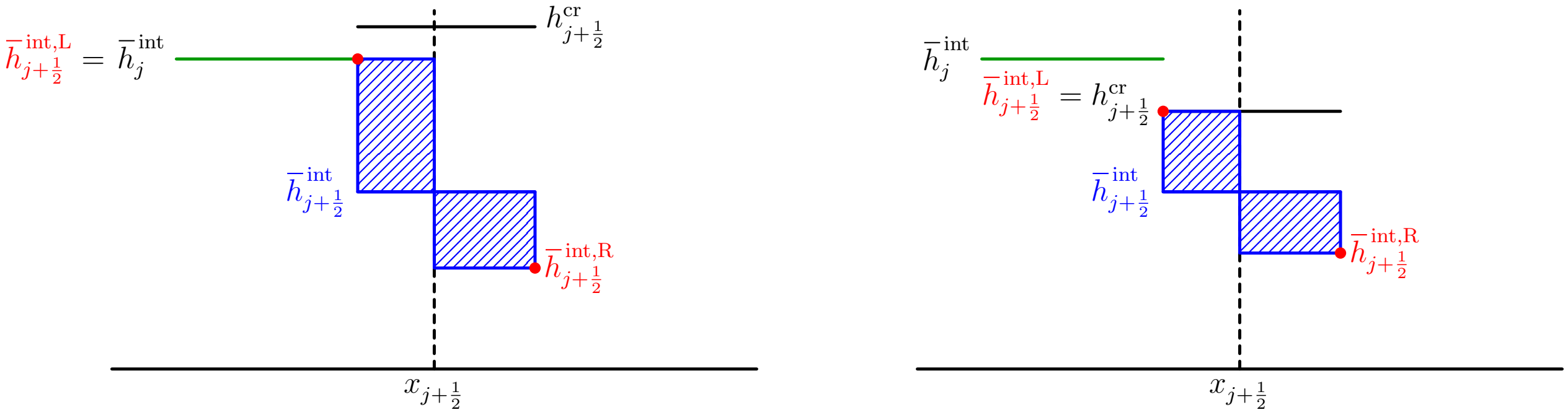

\item[(1b)] Otherwise, either both $\,\xbar{\bm U}^{\,\rm int}_j$ and $\,\xbar{\bm U}^{\,\rm int}_\jph$ are supercritical or they both are
subcritical and the limiting should be carried out based on the quantity $\widehat S^{\,\rm int,R}_\jph$, which can be used to ensure that
$\,\xbar h^{\,\rm int,R}_\jph$ satisfies
$\big(\,\xbar h^{\,\rm int}_\jph-h^{\rm cr}_\jph\big)\big(\,\xbar h^{\,\rm int,R}_\jph-h^{\rm cr}_\jph\big)\ge0$. This is achieved by
setting
\begin{equation*}
\delta h^{\rm int}_\jph={\rm minmod}\big(S^{\,\rm int,L}_\jph,\widehat S^{\,\rm int,R}_\jph\big),
\end{equation*}
and then substituting it into \eref{5.20}. This case is illustrated in Figure \ref{fig53}, where the left panel corresponds to the situation
in which $\delta h^{\rm int}_\jph=S^{\,\rm int,L}_\jph$, while the right panel corresponds to the situation in which
$\delta h^{\rm int}_\jph=\widehat S^{\,\rm int,R}_\jph$.
\end{itemize}
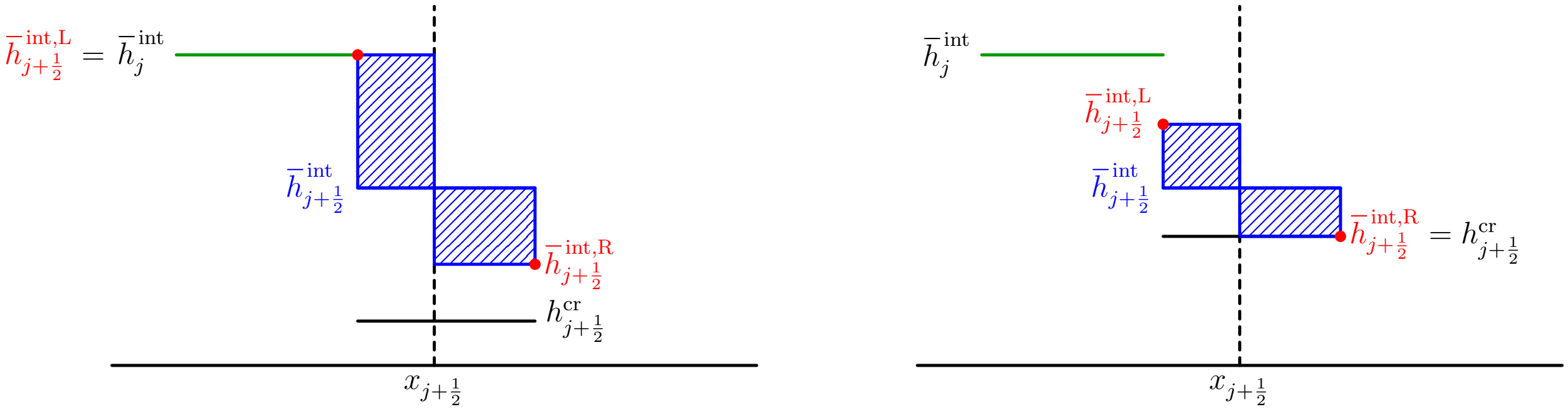
\begin{figure}[ht!]
\centering 
\begin{minipage}{0.45\textwidth}
\centering
\resizebox{0.9\textwidth}{!}{
\begin{tikzpicture}[line cap=round,line join=round,scale=1.1]
\path[use as bounding box] (-4.3,-0.35) rectangle (4.3,4.7);
\def\xL{-4}
\def\xR{4}
\def\xI{0}          
\def\yBase{0}
\def\yStar{2.2}
\def\yCR{0.55}
\def\xLeft{-0.95}
\def\xRight{1.25}
\def\ygreen{3.85}
\def\yBot{1.44}
\draw[very thick] (\xL,\yBase) -- (\xR,\yBase);
\node[below] at (\xI,\yBase)
{$x_\jph$};
\draw[very thick,dashed]
(\xI,\yBase) -- (\xI,4.45);
\draw[green!60!black,very thick]
(-3.2,\ygreen) -- (-0.95,\ygreen);
\node[left] at (-3.2,\ygreen)
{$\red{\xbar h^{\,\rm int,L}_\jph}=\,\xbar h^{\,\rm int}_j$};
\draw[very thick]
(\xLeft,\yCR) -- (\xRight,\yCR);
\node[right] at (\xRight,\yCR)
{$h^{\rm cr}_\jph$};
\fill[  
blue!15,
pattern=north east lines,
pattern color=blue
]       
(\xLeft,\yStar) rectangle (\xI,\ygreen);
\draw[blue, very thick]
(\xLeft,\yStar) rectangle (\xI,\ygreen);
\fill[red] (\xLeft,3.85) circle (2pt);
\fill[  
blue!15,
pattern=north east lines,
pattern color=blue
]       
(\xI,1.254) rectangle (\xRight,\yStar);
\draw[blue, very thick]
(\xI,{(\ygreen-\yStar)*(-\xLeft)/\xRight} ) rectangle (\xRight,\yStar);
\node[red,right] at (\xRight,{(\ygreen-\yStar)*(-\xLeft)/\xRight})
{$\xbar h^{\,\rm int,R}_\jph$};
(\xI,{(\ygreen-\yStar)*(-\xLeft)/\xRight} ) rectangle (\xRight,\yStar);
\fill[red] (\xRight,{(\ygreen-\yStar)*(-\xLeft)/\xRight}) circle (2pt);
\draw[blue,very thick]
(\xLeft,\yStar) -- (\xRight,\yStar);
\node[left] at (\xLeft,\yStar)
{$\blue{\xbar h^{\,\rm int}_\jph}$};
\end{tikzpicture}
}
\end{minipage}
\begin{minipage}{0.45\textwidth}
\centering
\resizebox{0.9\textwidth}{!}{
\begin{tikzpicture}[line cap=round,line join=round,scale=1.1]
\path[use as bounding box] (-4.3,-0.35) rectangle (4.3,4.7);
\def\xL{-4}
\def\xR{4}
\def\xI{0}          
\def\yBase{0}
\def\yStar{2.2}
\def\yCR{1.6}
\def\xLeft{-0.95}
\def\xRight{1.25}
\def\yBot{1.44}
\draw[very thick] (\xL,\yBase) -- (\xR,\yBase);
\node[below] at (\xI,\yBase)
{$x_\jph$};
\draw[very thick,dashed]
(\xI,\yBase) -- (\xI,4.45);
\draw[green!60!black,very thick]
(-3.2,3.85) -- (-0.95,3.85);
\node[left] at (-3.2,3.85)
{$\xbar h^{\,\rm int}_j$};
\draw[very thick]
(\xLeft,\yCR) -- (\xRight,\yCR);
\node[right] at (\xRight,\yCR)
{$\red{\xbar h^{\,\rm int,R}_\jph}=h^{\rm cr}_\jph$};
\fill[  
blue!15,
pattern=north east lines,
pattern color=blue
]       
(\xLeft,\yStar) rectangle (\xI,{\yStar+(\yStar-\yCR)*\xRight/(-\xLeft)});
\draw[blue, very thick]
(\xLeft,\yStar) rectangle (\xI,{\yStar+(\yStar-\yCR)*\xRight/(-\xLeft)});
\node[red,above left] at (\xLeft,{\yStar+(\yStar-\yCR)*\xRight/(-\xLeft)-0.3})
{$\xbar h^{\,\rm int,L}_\jph$};
\fill[red] (\xLeft,{\yStar+(\yStar-\yCR)*\xRight/(-\xLeft)}) circle (2pt);
\fill[  
blue!15,
pattern=north east lines,
pattern color=blue
]       
(\xI,\yCR) rectangle (\xRight,\yStar);
\draw[blue, very thick]
(\xI,\yCR) rectangle (\xRight,\yStar);
\fill[red] (\xRight,\yCR) circle (2pt);
\draw[blue,very thick]
(\xLeft,\yStar) -- (\xRight,\yStar);
\node[left] at (\xLeft,\yStar)
{$\blue{\xbar h^{\,\rm int}_\jph}$};
\end{tikzpicture}
}
\end{minipage}
\caption{\sf The same as in Figure \ref{fig52}, but for Case (1b).\label{fig53}}
\end{figure}

\noindent
($2$) We may also try to push the value $\,\xbar h^{\,\rm int,R}_\jph$ all way to $\,\xbar h^{\,\rm int}_{j+1}$, which results in the
following two possible cases:
\begin{itemize}
\item[(2a)] If $\big(h^{\rm cr}_\jph-\,\xbar h^{\,\rm int}_\jph\big)\big(\,\xbar h^{\,\rm int}_{j+1}-\,\xbar h^{\,\rm int}_\jph\big)>0$,
then we compute $\delta h^{\rm int}_\jph={\rm minmod}\big(S^{\,\rm int, R}_\jph,\widehat S^{\,\rm int,R}_\jph\big)$ and set
\begin{equation}
\xbar h^{\,2,\rm int,L}_\jph=\,\xbar h^{\,\rm int}_\jph+\frac{\delta h^{\rm int}_\jph}{a^{-,n}_\jph},\quad
\xbar h^{\,2,\rm int,R}_\jph=\,\xbar h^{\,\rm int}_\jph+\frac{\delta h^{\rm int}_\jph}{a^{+,n}_\jph}.
\label{5.21}
\end{equation}

\item[(2b)] Otherwise, either both $\,\xbar{\bm U}^{\,\rm int}_\jph$ and $\,\xbar{\bm U}^{\,\rm int}_{j+1}$ are supercritical or they both
are subcritical and the limiting should be carried out based on the quantity $\widehat S^{\,\rm int,L}_\jph$, which can be used to ensure
that $\,\xbar h^{\,\rm int,L}_\jph$ satisfies
$\big(\,\xbar h^{\,\rm int,L}_\jph-h^{\rm cr}_\jph\big)\big(\,\xbar h^{\,\rm int}_\jph-h^{\rm cr}_\jph\big)\ge0$. This is achieved by
setting
\begin{equation*}
\delta h^{\rm int}_\jph={\rm minmod}\big(S^{\,\rm int,R}_\jph,\widehat S^{\,\rm int,L}_\jph\big),
\end{equation*}
and then substituting it into \eref{5.21}.
\end{itemize}

\noindent
($3$) We set $\,\xbar h^{\,3,\rm int,L}_\jph=\,\xbar h^{\,3,\rm int,R}_\jph=\,\xbar h^{\,\rm int}_\jph$, so that $\delta h^{\rm int}_\jph=0$
and no jump in $h$ is enforced.

\smallskip
To select $\,\xbar h^{\,\rm int,L}_\jph$ and $\,\xbar h^{\,\rm int,R}_\jph$ from the above three options
$\big(\,\xbar h^{\,\ell,\rm int,L}_\jph,\,\xbar h^{\,\ell,\rm int,R}_\jph\big)$, $\ell=1,2,3$, we first introduce
\begin{equation}
\begin{aligned}
&E^{\ell,\rm int,L}_\jph=\frac{\big(\,\xbar q^{\,\rm int}_\jph\big)^2}{2\big(\,\xbar h^{\,\ell,\rm int,L}_\jph\big)^2}+
g\big(\,\xbar h^{\,\ell,\rm int,L}_\jph+Z^-_\jph\big),\quad E^{\ell,\rm int,R}_\jph=
\frac{\big(\,\xbar q^{\,\rm int}_\jph\big)^2}{2\big(\,\xbar h^{\,\ell,\rm int,R}_\jph\big)^2}+
g\big(\,\xbar h^{\,\ell,\rm int,R}_\jph+Z^+_\jph\big),
\end{aligned}
\label{5.22}
\end{equation}
and then proceed as follows.

\smallskip
\noindent
$\bullet$ If both $\min\!\big(\,\xbar h^{\,1,\rm int,L}_\jph,\,\xbar h^{\,1,\rm int,R}_\jph\big)<0$ and
$\min\!\big(\,\xbar h^{\,2,\rm int,L}_\jph,\,\xbar h^{\,2,\rm int,R}_\jph\big)<0$, we use option ($3$).

\smallskip
\noindent
$\bullet$ If $\min\!\big(\,\xbar h^{\,1,\rm int,L}_\jph,\,\xbar h^{\,1,\rm int,R}_\jph\big)<0$ and
$\min\!\big(\,\xbar h^{\,2,\rm int,L}_\jph,\,\xbar h^{\,2,\rm int,R}_\jph\big)>0$, then we use option ($k$), where $k$ satisfies
\begin{equation*}
\big|E^{k,\rm int,L}_\jph-E^{k,\rm int,R}_\jph\big|=\min\left\{\big|E^{2,\rm int,L}_\jph-E^{2,\rm int,R}_\jph\big|,
\big|E^{3,\rm int,L}_\jph-E^{3,\rm int,R}_\jph\big|\right\}.
\end{equation*}

\smallskip
\noindent
$\bullet$ If $\min\!\big(\,\xbar h^{\,1,\rm int,L}_\jph,\,\xbar h^{\,1,\rm int,R}_\jph\big)>0$ and
$\min\!\big(\,\xbar h^{\,2,\rm int,L}_\jph,\,\xbar h^{\,2,\rm int,R}_\jph\big)<0$, then we use option ($k$), where $k$ satisfies
\begin{equation*}
\big|E^{k,\rm int,L}_\jph-E^{k,\rm int,R}_\jph\big|=\min\left\{\big|E^{1,\rm int,L}_\jph-E^{1,\rm int,R}_\jph\big|,
\big|E^{3,\rm int,L}_\jph-E^{3,\rm int,R}_\jph\big|\right\}.
\end{equation*}

\smallskip
\noindent
$\bullet$ Finally, in the most likely case, that is, when $\min\!\big(\,\xbar h^{\,1,\rm int,L}_\jph,\,\xbar h^{\,1,\rm int,R}_\jph,
\,\xbar h^{\,2,\rm int,L}_\jph,\,\xbar h^{\,2,\rm int,R}_\jph\big)>0$, we use option ($k$), where $k$ satisfies
\begin{equation*}
\big|E^{k,\rm int,L}_\jph-E^{k,\rm int,R}_\jph\big|=\min\left\{\big|E^{1,\rm int,L}_\jph-E^{1,\rm int,R}_\jph\big|,
\big|E^{2,\rm int,L}_\jph-E^{2,\rm int,R}_\jph\big|,\big|E^{3,\rm int,L}_\jph-E^{3,\rm int,R}_\jph\big|\right\}.
\end{equation*}

\noindent
This way, we reduce the jumps between $E^{\rm int, L}_\jph$ and $E^{\rm int, R}_\jph$ without introducing any negative intermediate values
of $h$.

Equipped with the quantities $\delta h^{\rm int}_\jph$, we follow the steps in \cite{kurganov2023new} and pass to the semi-discrete limit to
end up with \eref{2.1}, \eref{5.9} with 
\begin{equation}
\delta q_\jph=0\quad\mbox{and}\quad\delta h_\jph=\lim_{\dt^n\to0}\delta h^{\rm int}_\jph.
\label{5.23}
\end{equation}
The limiting term $\delta h_\jph$ is obtained using the same algorithm the term $\delta h^{\rm int}_\jph$ was derived, but with
$\,\xbar h^{\,\rm int}_j$, $\,\xbar h^{\,\rm int}_{j+1}$, $\,\xbar h^{\,\rm int}_\jph$, and $\,\xbar q^{\,\rm int}_\jph$ being replaced with
$h^-_\jph$, $h^+_\jph$, $h^*_\jph$, and $q^*_\jph$, respectively, where $h^*_\jph$ is given by \eref{5.14} and
\begin{equation}
q_\jph^*=\frac{a_\jph^+q_\jph^+-a_\jph^-q_\jph^--\left(F^{(2)}\big(\bm U^+_\jph\big)-F^{(2)}\big(\bm U^-_\jph\big)\right)+
B^{\,\rm new}_{\bm\Psi,\jph}}{a_\jph^+-a_\jph^-}.
\label{5.24}
\end{equation}
In addition, the one-sided local speeds $a^{\pm,n}_\jph$ in \eref{5.19} are being replaced by $a^\pm_\jph$ given by \eref{2.4}.
\begin{remark}
When the first-order WB LD PCCU scheme is designed, a piecewise constant reconstruction is used and hence $h^+_\jph=\,\xbar h_{j+1}$,
$h^-_\jph=\,\xbar h_j$, $q^+_\jph=\,\xbar q_{j+1}$, $q^-_\jph=\,\xbar q_j$, $Z^+_\jph=Z_{j+1}$, and $Z^-_\jph=Z_j$.
\end{remark}

\subsection{Key Properties of the First-Order WB LD PCCU Scheme}
In this section, we establish three key properties of the first-order WB LD PCCU scheme based on the numerical flux introduced in
\S\ref{sec523}. First, we will prove the positivity-preserving and WB properties, and then we will show that when the bottom topography is
flat, the scheme reduces to a consistent approximation of the corresponding hyperbolic system of conservation laws $\U_t+\F(\U)_x=\bm0$ with
$\U$ and $\F$ given by \eref{1.2}.
\begin{theorem}
1. If at a certain time level $t=t^n$, $\,\xbar h^{\,n}_j>0$ for all $j$, then at the next time level $t=t^{n+1}$, $\,\xbar h^{\,n+1}_j>0$
under the CFL condition
\begin{equation}
\dt^n\le\frac{\dx}{2a_{\max}},\quad a_{\max}=\max_j\big\{a^+_\jph,-a^-_\jph\big\},
\label{5.25}
\end{equation}
provided the ODE system \eref{2.1}, \eref{5.9}, \eref{5.23} is discretized using the forward Euler method.

2. If $\,\xbar q_j\equiv\widehat q$, $E_j\equiv\widehat E$, $\,\xbar h_j>0$, and $\sigma_j\sigma_{j+1}\ge0$ for all $j$, where $\widehat q$
and $\widehat E$ are constants and $\sigma_j$ are given by \eref{5.6}, then the RHS of \eref{2.1} vanishes so that
\begin{equation}
\frac{{\rm d}}{{\rm d}t}\,\xbar{\bm U}_j\equiv0,\quad\forall j.
\label{5.26}
\end{equation}

3. If $\,\xbar h_j>0$ and $Z_j\equiv{\rm Const}$ for all $j$, then the ODE system \eref{2.1}, \eref{5.9}, \eref{5.23} reduces to
\begin{equation*}
\frac{{\rm d}}{{\rm d}t}\,\xbar{\bm U}_j=-\frac{\bm{{\cal F}}_\jph-\bm{{\cal F}}_\jmh}{\dx},
\end{equation*}
where
\begin{equation*}
\bm{{\cal F}}_\jph=\frac{a_\jph^+\bm F(\,\xbar{\U}_j)-a_\jph^-\bm F(\,\xbar{\U}_{j+1})}{a_\jph^+-a_\jph^-}+
\frac{a_\jph^+a_\jph^-}{a_\jph^+-a_\jph^-}\Big(\,\xbar{\U}_{j+1}-\,\xbar{\U}_j\Big). 
\end{equation*}
\end{theorem}
\begin{proof}
1. It should be observed that the first component of the ODE system \eref{2.1}, \eref{5.9}, \eref{5.23} equipped with the forward Euler time
discretization can be rewritten as
\begin{equation*}
\xbar h^{\,n+1}_j=\bigg[1-\frac{\dt^n}{\dx}\big(a^+_\jmh-a^-_\jph\big)\bigg]\,\xbar h^{\,n}_j+\frac{\dt^n}{\dx}a^+_\jmh h^{*,+}_\jmh-
\frac{\dt^n}{\dx}a^-_\jph h^{*,-}_\jph,
\end{equation*}
where
$$
h^{*,\pm}_\jph=h^*_\jph+\frac{\delta h_\jph}{a^\pm_\jph}.
$$
Under the CFL condition \eref{5.25}, $\,\xbar h^{\,n+1}_j$ is a convex combination of $\,\xbar h^{\,n}_j>0$ and the quantities
$h^{*,\pm}_\jmh$, which are nonnegative. The latter is true since the values $h^{*,\pm}_\jph$ are obtained according to the algorithm
introduced in \S\ref{sec523} and hence their nonnegativity is guaranteed since $h^*_\jph$ given by \eref{5.14} is nonnegative provided the
one-sided local speeds are computed by \eref{2.4}. Therefore, $\,\xbar h^{\,n+1}_j>0$ for all $j$.   

2. We only establish the proof in the case when $Z_j\ne Z_{j+1}$ (if $Z_{j+1}=Z_j$, then the steady-state solution satisfies $h_{j+1}=h_j$
and \eref{5.26} immediately follows).

First, we notice that at steady states $\,\xbar q_j\equiv\widehat q$, and hence \eref{5.14} reduces to
\begin{equation}
h_\jph^*=\frac{a_\jph^+\,\xbar h_{j+1}-a_\jph^-\,\xbar h_j}{a_\jph^+-a_\jph^-}.
\label{5.27}
\end{equation}
In addition, since $E_j\equiv\widehat E$ and $\sigma_j\sigma_{j+1}\ge0$, Theorem \ref{thm51}, \eref{2.11}, and \eref{5.24} imply that
$B^{\,\rm new}_{\bm\Psi,\jph}=F^{(2)}(\,\xbar{\U}_{j+1})-F^{(2)}(\,\xbar{\U}_j)$, and hence $q_\jph^*\equiv\widehat q$. Moreover,
$h^{\rm cr}_\jph\equiv h^{\rm cr}:=(\widehat q^{\,2}/g)^{\frac{1}{3}}$ and \eref{5.6} implies
\begin{equation}
\big(\,\xbar h_j-h^{\rm cr}_\jph\big)\big(\,\xbar h_{j+1}-h^{\rm cr}_\jph\big)\ge0.
\label{5.28}
\end{equation}
Next, we consider the numerical fluxes \eref{5.9}, which reduce at the steady states to
\begin{equation*}
{\cal K}^{(1)}_\jph=\widehat q+\frac{a_\jph^+a_\jph^-}{a_\jph^+-a_\jph^-}\Big(\,\xbar h_{j+1}-\,\xbar h_j\Big)+\delta h_\jph,\quad
{\cal K}^{(2)}_\jph\equiv{\rm Const}.
\end{equation*}
We will now show that ${\cal K}^{(1)}_\jph\equiv\widehat q$ so that $\bm{{\cal K}}_\jph\equiv\textbf{Const}$, which immediately implies
\eref{5.26}.

We need to consider the following four possible cases:
\begin{itemize}
\item[(i)] $\,\xbar h_{j+1}>\,\xbar h_j\ge h^{\rm cr}$,\quad(ii) $h^{\rm cr}\ge\,\xbar h_{j+1}>\,\xbar h_j$,
\quad(iii) $\,\xbar h_{j+1}<\,\xbar h_j\le h^{\rm cr}$,\quad(iv) $h^{\rm cr}\le\,\xbar h_{j+1}<\,\xbar h_j$.
\end{itemize}
We begin with case (i), in which \eref{5.27} and \eref{5.28} imply
$$
\big(\,\xbar h_j-h^*_\jph\big)\big(h^{\rm cr}_\jph-h^*_\jph\big)>0,\quad
\big(h^{\rm cr}_\jph-h^*_\jph\big)\big(\,\xbar h_{j+1}-h^*_\jph\big)<0,
$$
and
$$
{\rm minmod}\big(S^{\,\rm *,L}_\jph,\widehat S^{\,\rm *,L}_\jph\big)=S^{\,\rm *,L}_\jph,\quad
{\rm minmod}\big(S^{\,\rm *,R}_\jph,\widehat S^{\,\rm *,L}_\jph\big)=S^{\,\rm *,R}_\jph,
$$
where the quantities $S^{\,\rm *,L(R)}_\jph$ and $\widehat S^{\,\rm *,L(R)}_\jph$ are obtained as in \eref{5.19}, but in the semi-discrete
limit as $\dt^n\to0$ so that
\begin{equation*}
\begin{aligned}
&S^{\,\rm *,R}_\jph=a^+_\jph\big(\,\xbar h_{j+1}-h^*_\jph\big),&&S^{\,\rm *,L}_\jph=-a^-_\jph\big(h^*_\jph-\,\xbar h_j),\\
&\widehat S^{\,\rm *,R}_\jph=a^+_\jph\big(h^{\rm cr}-h^*_\jph\big),&&\widehat S^{\,\rm *,L}_\jph=-a^-_\jph\big(h^*_\jph-h^{\rm cr}\big).
\end{aligned}
\end{equation*}
Cases (ii)--(iv) are treated in a similar manner.

In all of the four cases, the procedure in \S\ref{sec523} would lead to
\begin{equation*}
h^{\,1,\rm int,L}_\jph=h^{\,2,\rm int,L}_\jph=\,\xbar h_j,\quad h^{\,1,\rm int,R}_\jph=h^{\,2,\rm int,R}_\jph=\,\xbar h_{j+1},
\end{equation*}
so that $\big|E^{1,\rm int,L}_\jph-E^{1,\rm int,R}_\jph\big|=\big|E^{2,\rm int,L}_\jph-E^{2,\rm int,R}_\jph\big|=0$, and thus 
\begin{equation*}
\delta h_\jph=\lim_{\dt^n\to0}\delta h^{\rm int}_\jph=-\frac{a_\jph^+a_\jph^-}{a_\jph^+-a_\jph^-}\Big(\,\xbar h_{j+1}-\,\xbar h_j\Big).
\end{equation*}
This implies ${\cal K}^{(1)}_\jph\equiv\widehat q$, which completes the proof of part 2.

3. Since $Z_j\equiv{\rm Const}$, we use \eref{5.3}--\eref{5.4} to obtain $B^{\,\rm new}_{\bm\Psi,\jph}\equiv0$, so that
$\K^-_\jph=\F(\,\xbar{\U}_j)$ and $\K^+_\jph=\F(\,\xbar{\U}_{j+1})$. Therefore, \eref{5.9} reduces to
\begin{equation*}
\bm{{\cal K}}_\jph=\frac{a_\jph^+\bm F(\,\xbar{\U}_j)-a_\jph^-\bm F(\,\xbar{\U}_{j+1})}{a_\jph^+-a_\jph^-}+
\frac{a_\jph^+a_\jph^-}{a_\jph^+-a_\jph^-}\Big(\,\xbar{\U}_{j+1}-\,\xbar{\U}_j\Big)+\delta\U_\jph,\quad
\delta\U_\jph=\begin{pmatrix}\delta h_\jph\\0\\0\end{pmatrix}.
\end{equation*}
It remains to show that $\delta h_\jph=0$.

First, it should be observed that in the case of a flat bottom topography 
\begin{equation*}
\big|E^{3,\rm int,L}_\jph-E^{3,\rm int,R}_\jph\big|=0,
\end{equation*}
which corresponds to $\delta h^{\rm int}_\jph=0$. The other two differences, $\big|E^{1,\rm int,L}_\jph-E^{1,\rm int,R}_\jph\big|$ and
$\big|E^{2,\rm int,L}_\jph-E^{2,\rm int,R}_\jph\big|$, will be positive if $\delta h^{\rm int}_\jph\ne0$. Indeed, let us consider the former
difference, use \eref{5.20} and \eref{5.22}, and introduce the notation $\xi:=\delta h^{\rm int}_\jph$ to obtain
\begin{equation*}
\begin{aligned}
&E^{1,\rm int,R}_\jph-E^{1,\rm int,L}_\jph=f(\xi)\\
&f(\xi):=\frac{\big(\,\xbar q^{\,\rm\,int}_\jph\big)^2}{2}
\left[\frac{1}{\bigg(\,\xbar h^{\,\rm int}_\jph+\dfrac{\xi}{a^{+,n}_\jph}\bigg)^2}-
\frac{1}{\bigg(\,\xbar h^{\,\rm int}_\jph+\dfrac{\xi}{a^{-,n}_\jph}\bigg)^2}\right]+
g\xi\Bigg(\frac{1}{a^{+,n}_\jph}-\frac{1}{a^{-,n}_\jph}\Bigg).
\end{aligned}
\end{equation*}
It is clear that $f(0)=0$ and to show that $|f(\xi)|>0$ for $\xi\ne0$, we first differentiate $f$ to obtain
\begin{equation*}
f'(\xi)=\frac{1}{a^{+,n}_\jph}\left(g-\frac{\big(\,\xbar q^{\,\rm int}_\jph\big)^2}
{\bigg(\,\xbar h^{\,\rm int}_\jph+\dfrac{\xi}{a^{+,n}_\jph}\bigg)^3}\right)-
\frac{1}{a^{-,n}_\jph}\left(g-\frac{\big(\,\xbar q^{\,\rm int}_\jph\big)^2}
{\bigg(\,\xbar h^{\,\rm int}_\jph+\dfrac{\xi}{a^{-,n}_\jph}\bigg)^3}\right),
\end{equation*}
and therefore
\begin{equation*}
f'(0)=\Bigg(\frac{1}{a^{+,n}_\jph}-\frac{1}{a^{-,n}_\jph}\Bigg)\Bigg(g-\frac{\big(\,\xbar q^{\,\rm int}_\jph\big)^2}
{\big(\,\xbar h^{\,\rm int}_\jph\big)^3}\Bigg).
\end{equation*}
Since \eref{5.18} is enforced, one can verify that $f'(0)f'(\xi)\ge0$, and similarly
$$
f'(0)f'(r)\ge0,\quad\forall r\in[\min(0,\xi),\max(0,\xi)].
$$
Therefore 
$$
f'(r)>0\quad\mbox{or}\quad f'(r)<0,\quad\forall r\in(\min(0,\xi),\max(0,\xi))
$$
unless $f'(0)=0$, which can occur only if $\,\xbar h^{\,\rm int}_\jph=h^{\rm cr}_\jph$, which implies
$\,\xbar h^{\,1,\rm int,L}_\jph=\,\xbar h^{\,1,\rm int,R}_\jph=\,\xbar h^{\,\rm int}_\jph$ and hence $\delta h^{\rm int}_\jph=0$. Otherwise,
$f(\xi)$ is monotone increasing or decreasing in the interval $[\min(0,\xi),\max(0,\xi)]$, which clearly indicates that $|f(\xi)|>0$ for
$\xi\ne0$. 

One can prove in a similar manner that $\big|E^{2,\rm int,L}_\jph-E^{2,\rm int,R}_\jph\big|>0$ unless $\delta h^{\rm int}_\jph=0$.
Therefore, $\delta h_\jph=\lim_{\dt^n\to0}\delta h^{\rm int}_\jph=0$, which completes the proof of the theorem.
\end{proof}
  
\section{High-Order WB LD PCCU Schemes}\label{sec6}
In this section, we extend the first-order WB LD PCCU scheme \eref{2.1}, \eref{5.9} with the anti-diffusion term given in \S\ref{sec523} to
the second and fifth orders of accuracy.

\subsection{Second-Order WB LD PCCU Scheme}\label{sec61}
The second-order WB LD PCCU scheme still reads as \eref{2.1}, \eref{5.9} but the reconstructed point values are now supposed to be
second-order accurate. To this end, we follow \S\ref{sec2} to obtain
${\cal \E}^\pm_{j\mp\hf}=\big(q^\pm_{j\mp\hf},E^\pm_{j\mp\hf},Z^\pm_{j\mp\hf}\big)^\top$, $B_j$, and $B_{\bm\Psi,\jph}$. However, the
reconstruction procedure described in \S\ref{sec2} as well as the way $B_j$ and $B_{\bm\Psi,\jph}$ are computed, should be modified to
prevent the drawbacks specified in \S\ref{sec3}.
 
First, we replace the reconstructed values of $Z$ at the cell interfaces, which are at least $\dx$ away from the discontinuities in $Z$,
with 
\begin{equation}
Z^-_\jph=Z^+_\jph=Z\big(x_\jph\big).
\label{6.1}
\end{equation}
This is needed to guarantee that the resulting scheme is capable of exactly preserving continuous transcritical steady states. 

Second, we may need to modify the way $h^\pm_\jph$ are computed. We still reconstruct $\bm{{\cal E}}^\pm_{j\mp\hf}$ as in \S\ref{sec2}, and
try to obtain $h^\pm_{j\mp\hf}$ by solving the cubic equations
\begin{equation}
\omega\big(h^\pm_{j\mp\hf};\bm{{\cal E}}^\pm_{j\mp\hf}\big)=0,\quad\omega(h;\bm{{\cal E}}):=\frac{q^2}{2h^2}+g(h+Z)-E.
\label{6.2}
\end{equation}  
However, these equations may not always have positive roots, since the minimum of function $\omega\big(h;\bm{{\cal E}}^\pm_{j\mp\hf}\big)$
at $h\in(0,\infty)$, which we denote by
\begin{equation}
\omega^\pm_{\min}:=\omega\left(\Bigg(\frac{\big(q^\pm_{j\mp\hf}\big)^2}{g}\Bigg)^{\!\!\frac{1}{3}};\bm{{\cal E}}^\pm_{j\mp\hf}\right)=
\frac{3}{2}\big(gq^\pm_{j\mp\hf}\big)^{\frac{2}{3}}+gZ^\pm_{j\mp\hf}-E^\pm_{j\mp\hf},
\label{6.3}
\end{equation}
may be positive. Therefore, we need to modify the reconstructed values $\bm{{\cal E}}^\pm_{j\mp\hf}$. Notice that the equation
\begin{equation*} 
\omega(h;\bm{{\cal E}}_j):=\frac{\,\xbar q_j^{\,2}}{2h^2}+g(h+Z_j)-E_j=0
\end{equation*}  
has at least one positive root $\,\xbar h_j$, and therefore the minimum of $\omega(h;\bm{{\cal E}}_j)$ at $h\in(0,\infty)$ is
\begin{equation}
\omega_{\min}:=\omega\left(\Bigg(\frac{\,\xbar q^{\,2}_j}{g}\Bigg)^{\!\!\frac{1}{3}};\bm{{\cal E}}_j\right)=
\frac{3}{2}(g\,\xbar q_j)^{\frac{2}{3}}+gZ_j-E_j\le0.
\label{6.4}
\end{equation}
Notice that \eref{6.3} and \eref{6.4} can be written as
\begin{equation*}
\omega^\pm_{\min}=f_{\min}\big(\widetilde{\bm{{\cal E}}}^\pm_{{j\mp\hf}}\big)\quad\mbox{and}\quad
\omega_{\min}=f_{\min}(\widetilde{\bm{{\cal E}}}_j),
\end{equation*}
respectively, where $\widetilde{\bm{{\cal E}}}:=(q^{\frac{1}{3}},E,Z)^\top$ and
$f_{\min}(\widetilde{\bm{{\cal E}}})=\frac{3}{2}g^{\frac{2}{3}}\big(q^{\frac{1}{3}}\big)^2+gZ-E$ is a convex function of its arguments.
Therefore, we can limit $\widetilde{\bm{{\cal E}}}^\pm_{j\mp\hf}$ by replacing them with
\begin{equation}
\mathring{\bm{{\cal E}}}^\pm_{j\mp\hf}=\eta^\pm_{j\mp\hf}\widetilde{\bm{{\cal E}}}^\pm_{j\mp\hf}+
\big(1-\eta^\pm_{j\mp\hf}\big)\widetilde{\bm{{\cal E}}}_j,\quad\eta^\pm_{j\mp\hf}=
\begin{cases}1&\mbox{if } \omega^\pm_{\min}\le0,\\[0.5ex]\dfrac{\omega_{\min}}{\omega_{\min}-\omega^\pm_{\min}}&\mbox{otherwise}.\end{cases}
\label{6.5}
\end{equation}
Finally, we use \eref{6.5} to obtain the modified reconstructed values
$\bm{{\cal E}}^\pm_{j\mp\hf}=\big(q^\pm_{j\mp\hf},E^\pm_{j\mp\hf},Z^\pm_{j\mp\hf}\big)^\top$, where
$q^\pm_{j\mp\hf}=\big(\mathring q^\pm_{j\mp\hf}\big)^3$, $E^\pm_{j\mp\hf}=\mathring E^\pm_{j\mp\hf}$, and
$Z^\pm_{j\mp\hf}=\mathring Z^\pm_{j\mp\hf}$. The corresponding minimum $f_{\min}\big(\mathring{\bm{{\cal E}}}^\pm_{j\mp\hf}\big)$ satisfy
\begin{equation*}
f_{\min}\big(\mathring{\bm{{\cal E}}}^\pm_{j\mp\hf}\big)=f_{\min}\big(\eta_j\widetilde{\bm{{\cal E}}}^\pm_{j\mp\hf}+
(1-\eta_j)\widetilde{\bm{{\cal E}}}_j\big)\le\eta_j\omega^\pm_{\min}+(1-\eta_j)\omega_{\min}\le0.
\end{equation*}
This guarantees the existence of positive roots of the equations $\omega\big(h^\pm_{j\mp\hf};\bm{{\cal E}}^\pm_{j\mp\hf}\big)=0$. 
\begin{remark}
The modification introduced above guarantees the existence of positive $h^\pm_{j\mp\hf}$ under the assumption that $\omega_{\min}<0$.
However, in practice, $\omega_{\min}$ might be zero or a very small positive number due to rounding errors. In this case, we do not compute
$\mathring{\bm{{\cal E}}}^\pm_{j\mp\hf}$ and proceed as follows:
$$
\mbox{\rm if }\omega^+_{\min}>0~\Longrightarrow~h^-_\jph=\left(\frac{\,\xbar q_j^{\,2}}{g}\right)^{\!\!\frac{1}{3}};\qquad\mbox{\rm if }
\omega^-_{\min}>0~\Longrightarrow~h^+_\jmh=\left(\frac{\,\xbar q_j^{\,2}}{g}\right)^{\!\!\frac{1}{3}}.
$$
\end{remark}
\begin{remark}
Notice that the equations $\omega\big(h;\bm{{\cal E}}^\pm_{j\mp\hf}\big)=0$ typically have two positive roots (supercritical and subcritical
ones). To choose a proper one, we first compute the values $\check h^\pm_{j\mp\hf}$ using the generalized minmod limiter as in \eref{2.8},
and then calculate the corresponding Froude numbers
$\check{\rm Fr}^\pm_{j\mp\hf}=q^\pm_{j\mp\hf}/\sqrt{g\big(\check h^\pm_{j\mp\hf}\big)^3}$. If $\big|\check{\rm Fr}^+_\jmh\big|>1$, we choose
a supercritical root of $\omega\big(h;\bm{{\cal E}}^+_\jmh\big)=0$, otherwise we choose a subcritical one. Similarly, if
$\big|\check{\rm Fr}^-_\jph\big|>1$, we choose a supercritical root of $\omega\big(h;\bm{{\cal E}}^-_\jph\big)=0$, otherwise we choose a
subcritical one.
\end{remark}

Next, we follow the approach in \S\ref{sec51} and replace $B_{\bm\Psi,\jph}$ and $B_j$ by
\begin{equation*} 
B^{\,\rm new}_{\bm\Psi,\jph}=\left\{\begin{aligned}
&\max\{B_{\rm min,I},B_{\rm max,I}\}&&\mbox{if}~B_{\bm\Psi,\jph}>\max\{B_{\rm min,I},B_{\rm max,I}\},\\
&\min\{B_{\rm min,I},B_{\rm max,I}\}&&\mbox{if}~B_{\bm\Psi,\jph}<\min\{B_{\rm min,I},B_{\rm max,I}\},\\
&B_{\bm\Psi,\jph}&&\mbox{otherwise},
\end{aligned}\right.
\end{equation*}	
and 
\begin{equation*} 
B^{\,\rm new}_j=\left\{\begin{aligned}
&\max\{B_{\rm min,II},B_{\rm max,II}\}&&\mbox{if}~B_j>\max\{B_{\rm min,II},B_{\rm max,II}\},\\
&\min\{B_{\rm min,II},B_{\rm max,II}\}&&\mbox{if}~B_j<\min\{B_{\rm min,II},B_{\rm max,II}\},\\
&B_j&&\mbox{otherwise},
\end{aligned}\right.
\end{equation*}	
where
\begin{equation*}
\begin{aligned}
&B_{\rm min,I}:=-g\min\big\{h^-_\jph,h^+_\jph\big\}\big(Z^+_\jph-Z^-_\jph\big),\quad
B_{\rm max,I}:=-g\max\big\{h^-_\jph,h^+_\jph\big\}\big(Z^+_\jph-Z^-_\jph\big),\\
&B_{\rm min,II}:=-g\min\big\{h^+_\jmh,h_j\big\}\big(Z_j-Z^+_\jmh\big)-g\min\big\{h^-_\jph,h_j\big\}\big(Z^-_\jph-Z_j\big),\\
&B_{\rm max,II}:=-g\max\big\{h^+_\jmh,h_j\big\}\big(Z_j-Z^+_\jmh\big)-g\max\big\{h^-_\jph,h_j\big\}\big(Z^-_\jph-Z_j\big).
\end{aligned}
\end{equation*} 

\subsection{Fifth-Order WB LD PCCU Schemes}
In this section, we develop a fifth-order extension of the flux globalization based WB LD PCCU scheme within the FD A-WENO framework, in
which the point values of the computed solution, $\U_j:\approx\U(x_j,t)$, are evolved in time by numerically solving the following system of
ODEs:
\begin{equation}
\frac{{\rm d}}{{\rm d}t}\bm U_j=-\frac{\widetilde{\bm{{\cal K}}}_\jph-\widetilde{\bm{{\cal K}}}_\jmh}{\dx}.
\label{6.6}
\end{equation}
Here, $\widetilde{\bm{{\cal K}}}_\jph$ is the fifth-order global numerical flux given by 
\begin{equation}
\widetilde{\bm{{\cal K}}}_\jph=\bm{{\cal K}}_\jph-\frac{1}{24}(\dx)^2(\K_{xx})_\jph+\frac{7}{5760}(\dx)^4(\K_{xxxx})_\jph,
\label{6.7}
\end{equation}
where $\bm{{\cal K}}_\jph$ is the LDCU numerical flux \eref{5.9}, which depends on the reconstructed one-sided cell interface values
$\U^\pm_\jph$. To ensure the fifth order of accuracy, we compute the cell interface values of the equilibrium variables $q$ and $E$, as well
as the values of $Z$ at the cell interfaces where $Z$ is discontinuous, by the fifth-order Ai-WENO-Z interpolation, which was introduced in
\cite{WANG2022630} and its details can be found in \cite{FGKW2025104}. We then obtain $h^\pm_\jph$ precisely as in \S\ref{sec61} and use
$Z^-_\jph=Z^+_\jph=Z\big(x_\jph\big)$ at the cell interfaces, which are at least $\dx$ away from the discontinuities in $Z$. In addition,
the computation of $\B_j$ term used in \eref{2.10} has to be designed to maintain the fifth order of accuracy. To this end, we evaluate the
integral $\bm B_j\approx\int_{C_j}B(\bm U)\bm U_x\,{\rm d}x$ with the help of the same fifth-order Newton-Cotes quadrature, which was used
in \cite{FGKW2025104}.

Finally, the higher-order correction terms $(\K_{xx})_\jph$ and $(\K_{xxxx})_\jph$ in \eref{6.7} are approximated using the fourth- and
second-order central difference formulae, respectively, which were proposed in \cite{MR4923663}: 
\begin{equation*} 
\begin{aligned}
&(\K_{xx})_\jph=\frac{1}{12(\dx)^2}\left(-\bm{{\cal K}}_{j-\frac{3}{2}}+16\bm{{\cal K}}_\jmh-30\bm{{\cal K}}_\jph+
16\bm{{\cal K}}_{j+\frac{3}{2}}-\bm{{\cal K}}_{j+\frac{5}{2}}\right),\\
&(\K_{xxxx})_\jph=\frac{1}{(\dx)^4}\left(\bm{{\cal K}}_{j-\frac{3}{2}}-4\bm{{\cal K}}_\jmh+6\bm{{\cal K}}_\jph-
4\bm{{\cal K}}_{j+\frac{3}{2}}+\bm{{\cal K}}_{j+\frac{5}{2}}\right).
\end{aligned}
\end{equation*}
\begin{remark}
As in the case of the second-order scheme, the Ai-WENO-Z interpolation is applied to the equilibrium variables $\bm{{\cal E}}$, and then the
corresponding point values of $h$ are obtained by solving the cubic equations in \eref{6.2}, which is done precisely as described in
\S\ref{sec61}.
\end{remark}

\section{Numerical Examples}\label{sec7}
In this section, we test the proposed second- and fifth-order WB LD PCCU schemes on a series of numerical examples to demonstrate their
accuracy, robustness, and advantage over the second- and fifth-order WB PCCU schemes from \cite{CKLX202292} and \cite{CKX202587},
respectively. We will also compare the performance of the presented WB LD PCCU schemes with their simplified versions that used the
anti-diffusion terms \eref{5.12}--\eref{5.14}. The latter schemes will be referred to as Simplified schemes. In the second-order
computations, we will use the general minmod limiter with $\theta=1.3$. Unless otherwise stated, we will impose the free boundary conditions
and set the gravitational acceleration to $g=9.812$.

We integrate the ODE systems \eref{2.1} and \eref{6.6} using the three-stage third-order strong stability preserving (SSP) Runge–Kutta
method \cite{GST,GKS}. The time step is computed at each time level using the CFL condition \eref{5.25}, that is, with CFL$=0.5$.

\subsubsection*{Example 1 (Accuracy Test)}
We first check the experimental rate of convergence of the second- and fifth-order WB LD PCCU schemes by using the example from
\cite{CK201614,KP200705,NXS200729}. The initial conditions and bottom topography, 
\begin{equation*}
h(x,0)=5+e^{\cos(2\pi x)},\quad q(x,0)=\sin\big(\cos(2\pi x)\big),\quad Z(x)=\sin^2(\pi x),
\end{equation*}
are prescribed in the compuational domain $[0,1]$ subject to the periodic boundary conditions. 

We compute the numerical solutions by the second- and fifth-order order WB LD PCCU schemes on a sequence of uniform meshes with $\dx=1/100$,
$1/200$, $1/400$, $1/800$, $1/1600$, and $1/3200$ until the final time $t=0.1$. We then compute the $L^1$-errors and estimate the
experimental convergence rates using the following Runge formulae, which are based on the solutions computed on the three consecutive
uniform meshes with sizes $\dx$, $2\dx$, and $4\dx$ and denoted by $(\cdot)^{\dx}$, $(\cdot)^{2\dx}$, and $(\cdot)^{4\dx}$, respectively:
$$
{\rm Error}(\dx)\approx\frac{\delta_{12}^2}{\left|\delta_{12}-\delta_{24}\right|},\quad
{\rm Rate}(\dx)\approx\log_2\left(\frac{\delta_{24}}{\delta_{12}}\right),
$$
where, $\delta_{12}:=\|(\cdot)^{\dx}-(\cdot)^{2\dx}\|_{L^1}$ and $\delta_{24}:=\|(\cdot)^{2\dx}-(\cdot)^{4\dx}\|_{L^1}$. The obtained
results are reported in Table \ref{tab71}. One can observe that both second- and fifth-order schemes can achieve their formal orders.
\begin{table}[ht!]
\centering
\setlength{\tabcolsep}{3.5pt}
\renewcommand{\arraystretch}{1.15}
\begin{tabular}{|c|cc|cc|cc|cc|}
\hline
&\multicolumn{4}{c|}{Second-order scheme}&\multicolumn{4}{c|}{Fifth-order scheme}\\
\cline{2-5}\cline{6-9}&\multicolumn{2}{c|}{$h$}&\multicolumn{2}{c|}{$q$}&\multicolumn{2}{c|}{$h$}&\multicolumn{2}{c|}{$q$}\\
\cline{2-3}\cline{4-5}\cline{6-7}\cline{8-9}$\dx$&Error&Rate&Error&Rate&Error&Rate&Error&Rate\\
\hline
$1/200$&$9.55\cdot10^{-4}$&1.94&$1.31\cdot10^{-2}$&1.63&$3.17\cdot10^{-5}$&2.78&$2.45\cdot10^{-4}$&2.89\\
$1/400$&$2.96\cdot10^{-4}$&1.83&$1.97\cdot10^{-3}$&2.10&$5.89\cdot10^{-7}$&4.22&$5.05\cdot10^{-6}$&4.21\\
$1/800$&$6.41\cdot10^{-5}$&1.99&$5.01\cdot10^{-4}$&2.04&$1.25\cdot10^{-8}$&4.86&$1.07\cdot10^{-7}$&4.86\\
$1/1600$&$1.53\cdot10^{-5}$&2.02&$1.23\cdot10^{-4}$&2.04&$3.82\cdot10^{-10}$&4.97&$3.27\cdot10^{-9}$&4.97\\
$1/3200$&$3.85\cdot10^{-6}$&2.01&$3.13\cdot10^{-5}$&2.01&$1.24\cdot10^{-11}$&4.96&$1.03\cdot10^{-10}$&4.98\\
\hline
\end{tabular}
\caption{\sf Example 1: $L^1$-errors and experimental convergence rates for the second- and fifth-order WB LD PCCU schemes.\label{tab71}}
\end{table}

\subsubsection*{Example 2 (Stationary Contact Wave)}
In this example taken from \cite{BM2024}, we consider a Riemann problem over a discontinuous bottom topography to demonstrate that the
proposed second- and fifth-order WB LD PCCU schemes avoid preservation of a nonphysical steady state. The initial data are given by
\eref{3.1} and the gravitational acceleration is set to $g=9.81$. Recall that these data are at steady state
($\bm{{\cal E}}(x,0)={\rm\bf Const}$), but it is nonphysical and the physically relevant solution contains a propagating shock and two
rarefaction waves, one of which is attached to a stationary contact discontinuity.

\begin{figure}[ht!]
\centering
\includegraphics[width=0.35\linewidth]{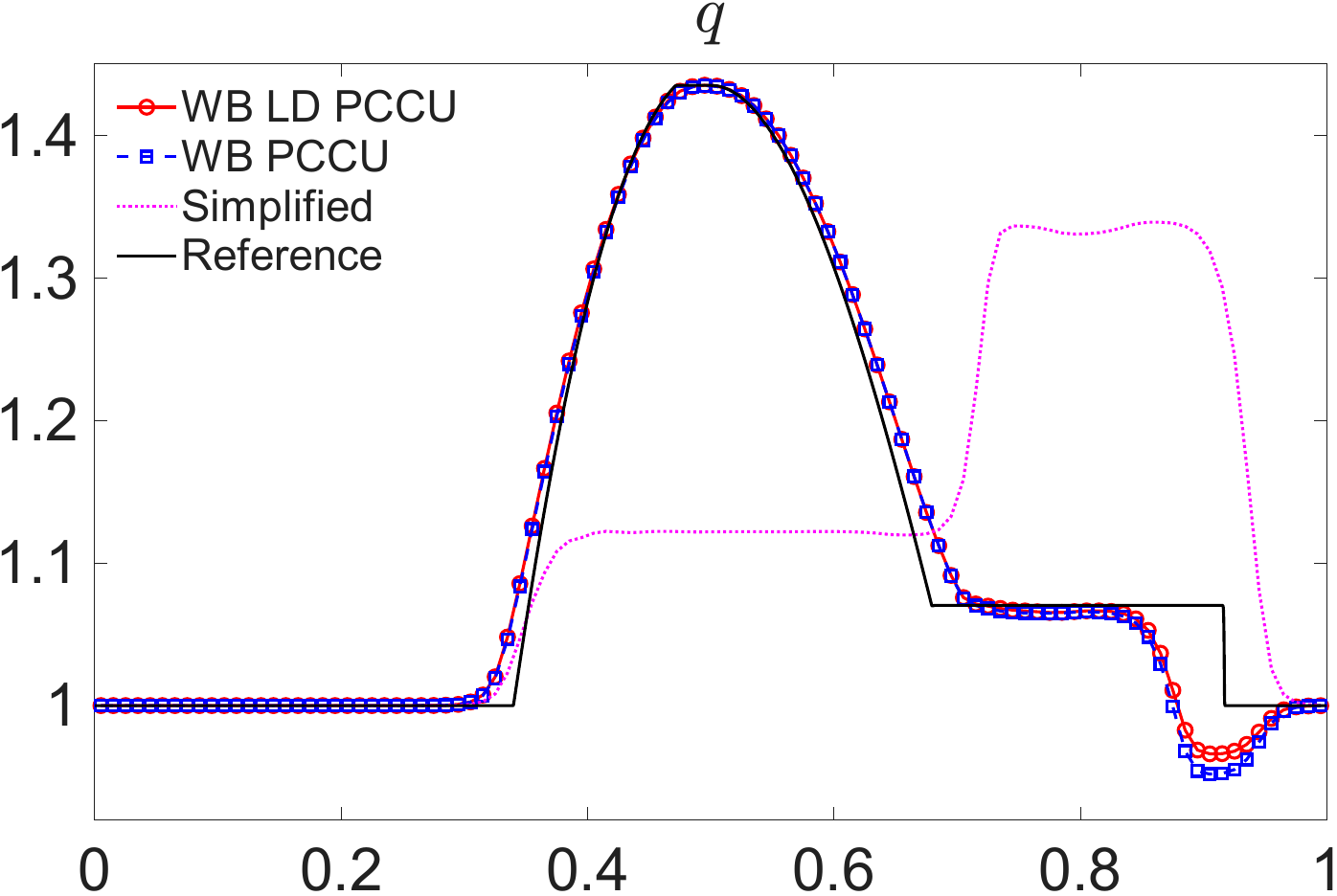}\hspace*{1.0cm}
\includegraphics[width=0.35\linewidth]{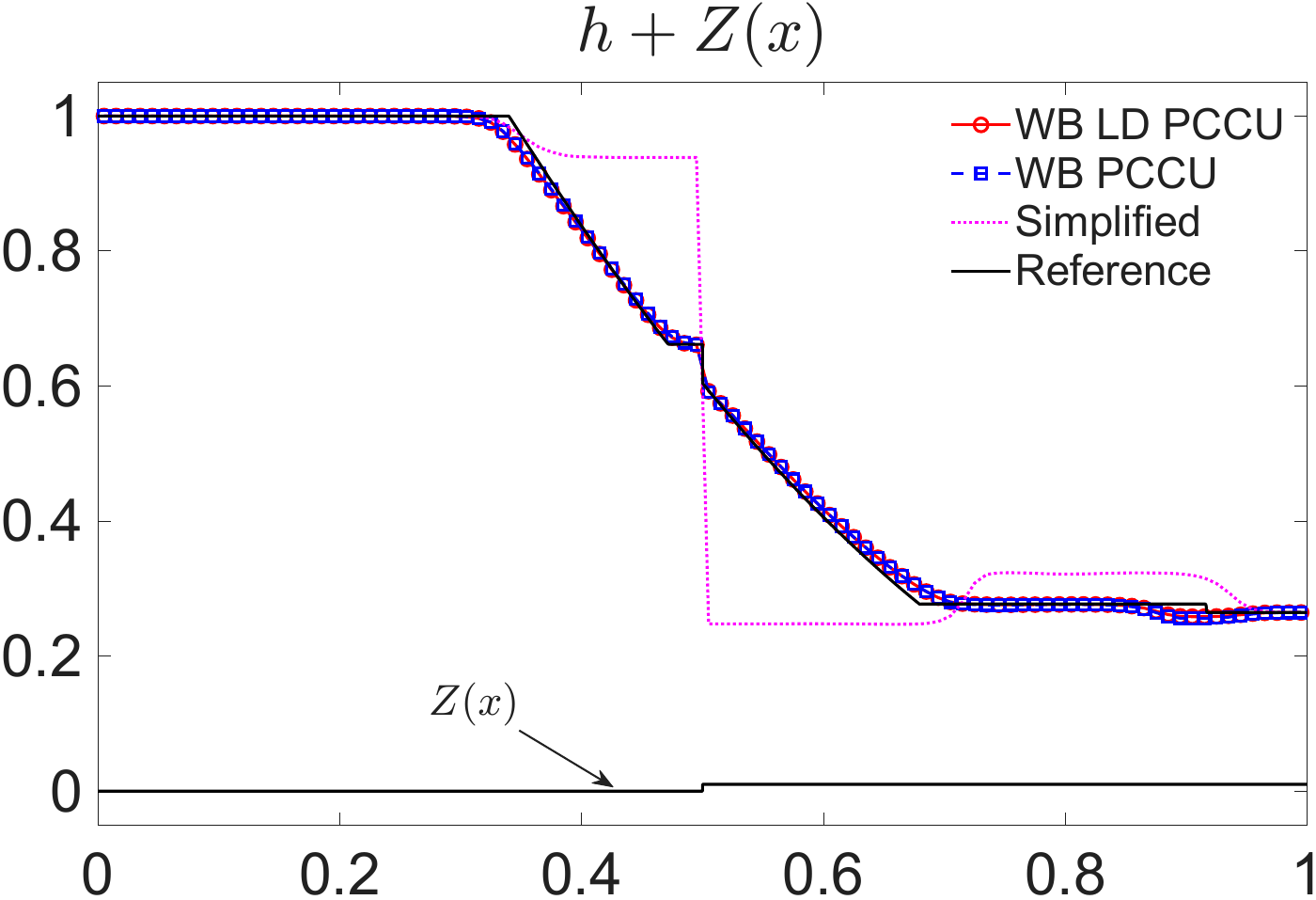}
\vskip8pt
\includegraphics[width=0.35\linewidth]{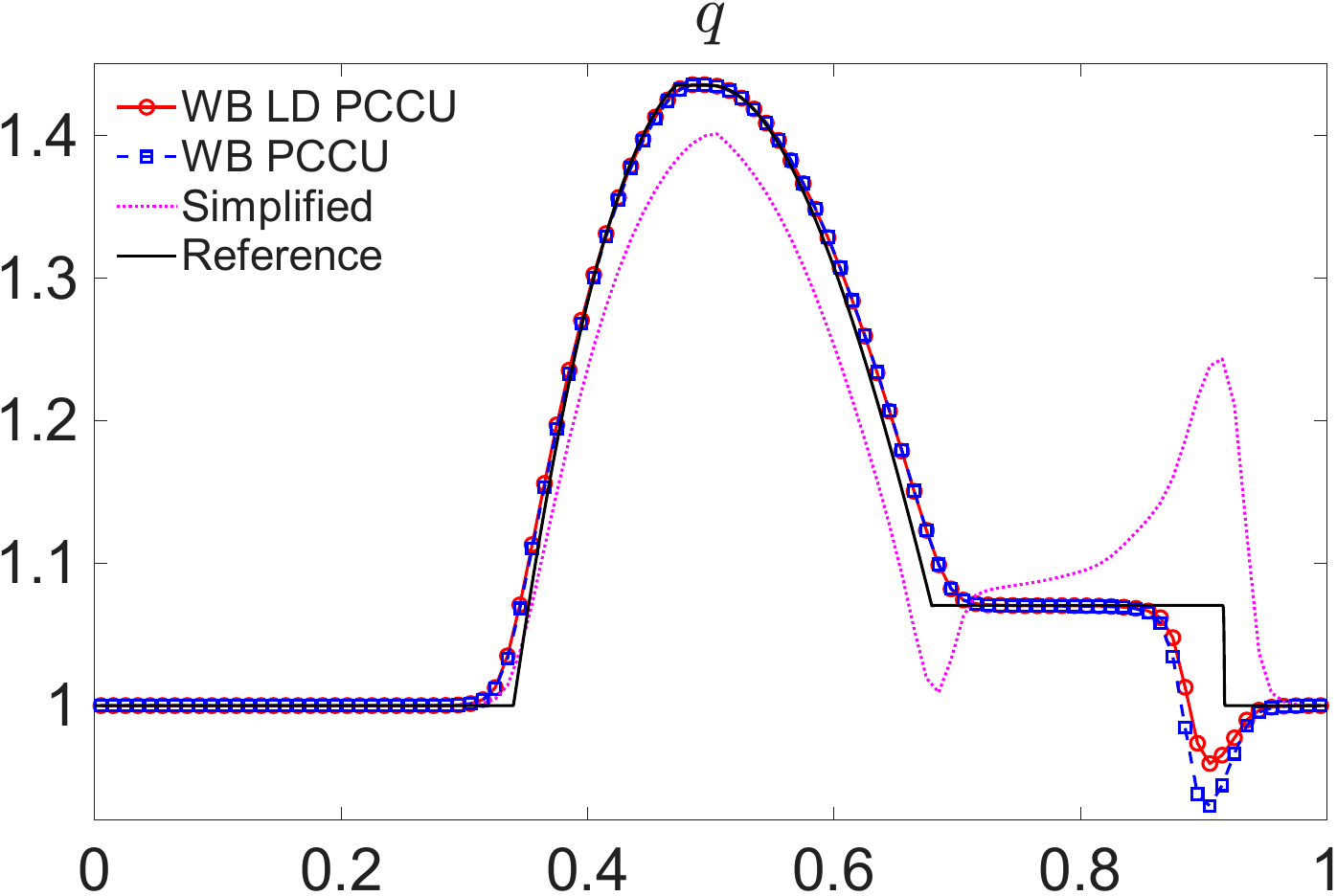}\hspace*{1.0cm}
\includegraphics[width=0.35\linewidth]{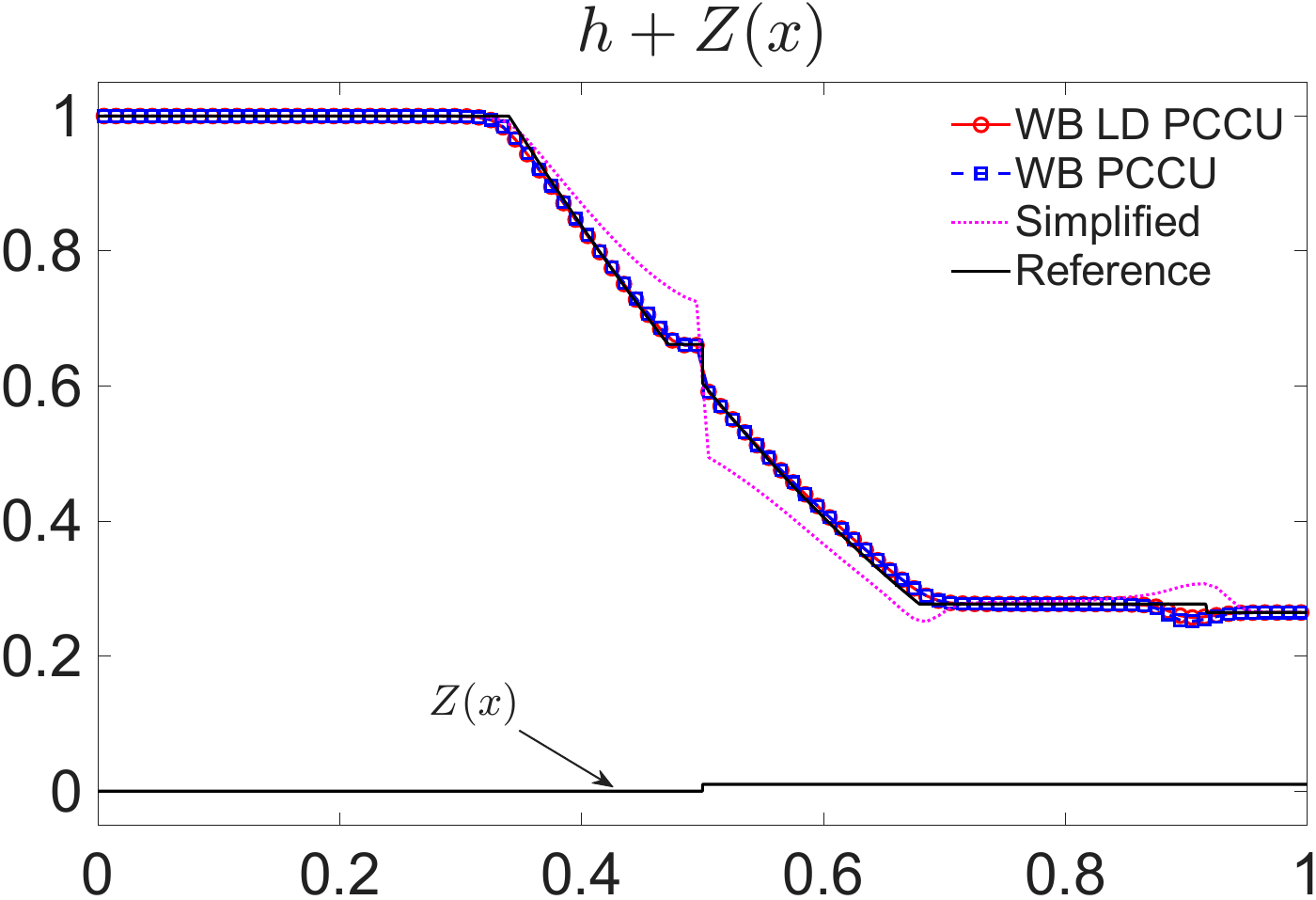}
\caption{\sf Example 2: Discharge $q$ (left column) and water surface $h+Z$ (right column) computed by the second-order (top row) and
fifth-order (bottom row) schemes.\label{fig71}}
\end{figure}

We compute the numerical solutions until the final time $t=0.075$ by the second- and fifth-order WB LD PCCU, WB PCCU, and Simplified schemes
on a uniform mesh with $\dx=1/100$. The obtained discharges $q$ and water surfaces $h+Z$ are presented in Figure \ref{fig71} together with
the reference solution computed using the second-order WB LD PCCU scheme on a much finer uniform mesh with $\dx=1/10000$. As one can
observe, the second- and fifth-order WB LD PCCU and WB PCCU schems are capable of capturing the rarefactions, shock and contact
discontinuities, and their results agree well with the reference solutions. Compared with the WB PCCU scheme, the WB LD PCCU scheme produces
a smaller undershoot in $q$ near the shock. The Simplified schemes, however, fail to capture the contact discontinuity at $x=0.5$ accurately
and produces a pronounced undershoot near $x=0.65$ and a large overshoot near the shock. Therefore, we will not test the Simplified schemes
in the remaining examples.

\subsubsection*{Example 3 (Riemann Problem)}
In this example, we consider the Riemann initial data taken from \cite{AMB2022450}:
\begin{equation*}
\big(h(x,0),u(x,0),Z(x)\big)=\begin{cases}(4.7,0.650918,0),&x<0,\\(0.8,2.048442,1),&x>0.\end{cases}
\end{equation*}
The gravitational acceleration is $g=1$ and the computational domain is $[-1,1.8]$.

\begin{figure}[ht!]
\centering
\includegraphics[width=0.35\linewidth]{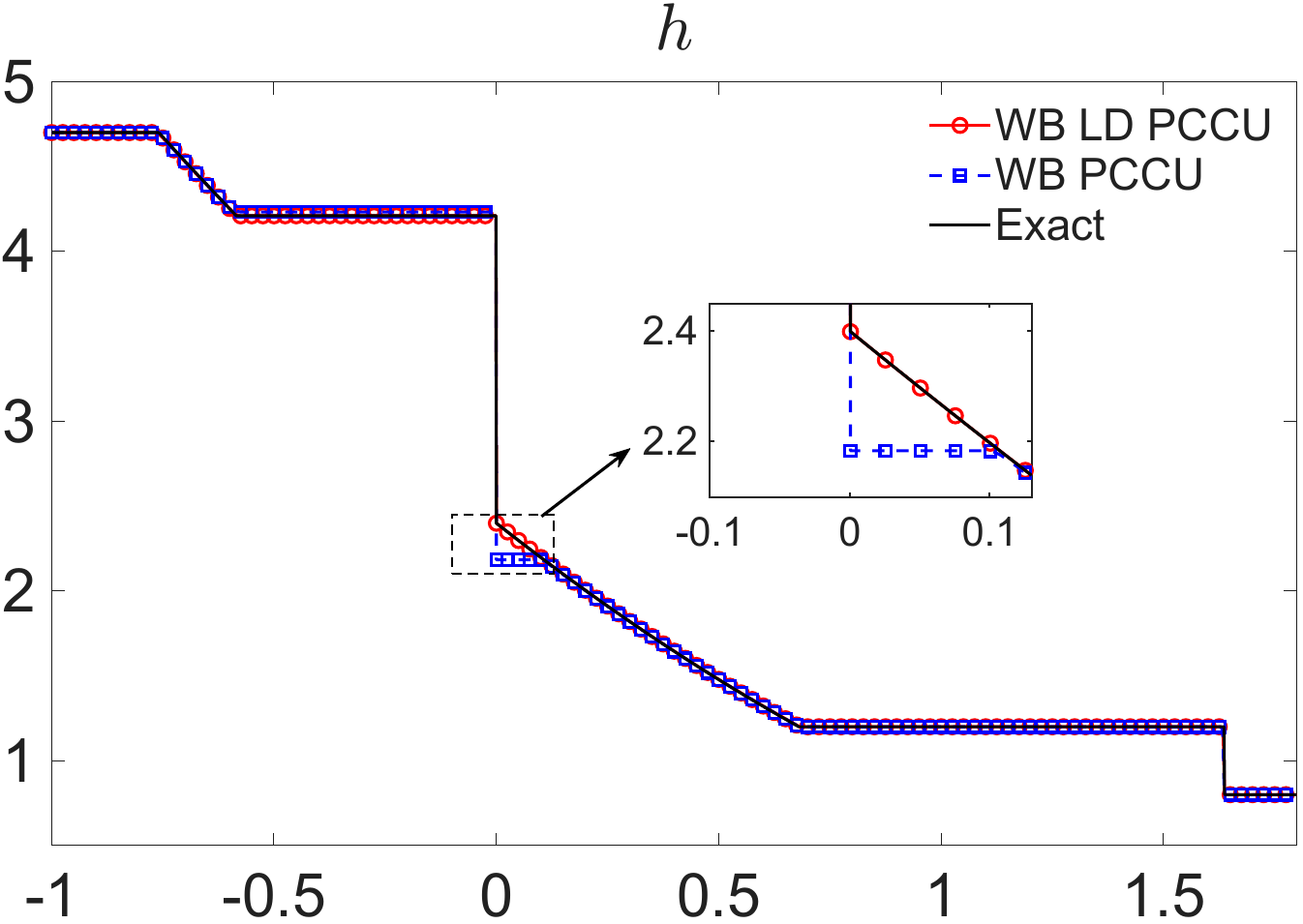}\hspace*{1.0cm}
\includegraphics[width=0.35\linewidth]{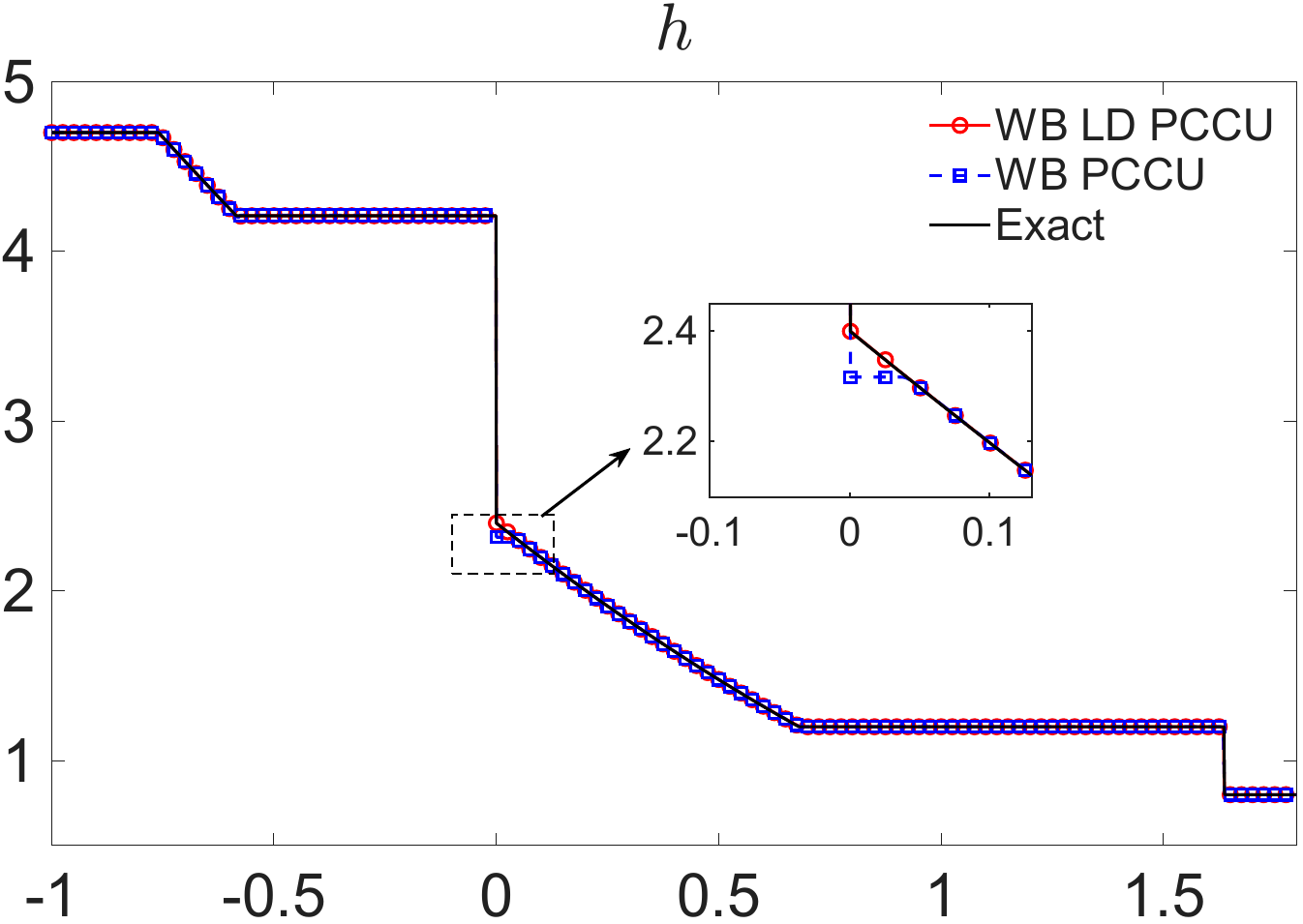}
\caption{\sf Example 3: Water depth $h$ computed by the second-order (left) and fifth-order (right) WB LD PCCU schemes.\label{fig72}}
\end{figure}

We compute the numerical solutions by the second- and fifth-order WB LD PCCU and WB PCCU schemes until the final time $t=0.5$ on a uniform
mesh with $\dx=1/1000$. The obtained water depths $h$, plotted in Figure \ref{fig72}, agree well with the exact solution taken from
\cite{AMB2022450} except for the area near the steady contact wave, which is not accurately captured by the WB PCCU schemes; see zoom at
$[-0.1,0.13]$. The second-order WB PCCU solution produces an artificial plateau immediately to the right of $x=0$, while the WB LD PCCU
solution closely follows the exact solution. At fifth order, the discrepancy in the WB PCCU solution becomes smaller but remains visible
near the stationary contact wave. In addition, to quantify this agreement, we compute the $L^1$-errors with respect to the exact solution on
a sequence of uniform meshes with $\dx=1/100$, $1/200$, $1/400$, $1/800$, and $1/1600$. Table \ref{tab72} shows that the errors of both
second- and fifth-order WB LD PCCU schemes are approximately ${\cal O}(\dx)$, indicating first-order convergence to the exact solution: this
low order of convergence is expected since the captured solution is discontinuous. On the other hand, both the second- and fifth-order WB
PCCU schemes exhibit much slower experimental convergence rates, which dramatically reduce when the mesh is refined. This occurs since both
WB PCCU solutions seem to converge to wrong weak solutions.
\begin{table}[ht!]
\centering
\setlength{\tabcolsep}{3.5pt}
\renewcommand{\arraystretch}{1.15}
\begin{tabular}{|c|cc|cc|cc|cc|}
\hline
&\multicolumn{4}{c|}{Second-order scheme}&\multicolumn{4}{c|}{Fifth-order scheme}\\
\cline{2-5}\cline{6-9}
&\multicolumn{2}{c|}{WB LD PCCU}&\multicolumn{2}{c|}{WB PCCU}&\multicolumn{2}{c|}{WB LD PCCU}&\multicolumn{2}{c|}{WB PCCU}\\
\cline{2-3}\cline{4-5}\cline{6-7}\cline{8-9}
$\dx$&Error&Rate&Error&Rate&Error&Rate&Error&Rate\\
\hline
$1/100$&$1.86\cdot10^{-2}$&$-$&$4.57\cdot10^{-2}$&$-$&$4.76\cdot10^{-3}$&$-$&$5.89\cdot10^{-3}$&$-$\\
$1/200$&$8.77\cdot10^{-3}$&1.09&$3.48\cdot10^{-2}$&0.40&$2.17\cdot10^{-3}$&1.13&$3.37\cdot10^{-3}$&0.81\\
$1/400$&$4.63\cdot10^{-3}$&0.92&$3.02\cdot10^{-2}$&0.20&$1.20\cdot10^{-3}$&0.85&$2.44\cdot10^{-3}$&0.47\\
$1/800$&$2.18\cdot10^{-3}$&1.09&$2.76\cdot10^{-2}$&0.13&$5.45\cdot10^{-4}$&1.14&$1.81\cdot10^{-3}$&0.43\\
$1/1600$&$1.16\cdot10^{-3}$&0.90&$2.68\cdot10^{-2}$&0.04&$3.07\cdot10^{-4}$&0.83&$1.58\cdot10^{-3}$&0.19\\
\hline
\end{tabular}
\caption{\sf Example 3: $L^1$-errors in the water depth $h$ and experimental convergence rates for the WB LD PCCU and WB PCCU schemes.
\label{tab72}}
\end{table}

\subsubsection*{Example 4 (Transcritical Steady State and Its Small Perturbation)}
In this example, which is taken from \cite{CK201614,V1999497,CKLX202292}, we study the convergence in time of the numerical solutions
computed by the second- and fifth-order WB LD PCCU and WB PCCU schemes towards steady flows over a hump described by
\begin{equation*}
Z(x)=\begin{cases}0.2-0.05(x-10)^2&\mbox{ if }8\le x\le12,\\0&\mbox{ otherwise}.\end{cases}
\end{equation*}
The initial and boundary conditions given by
\begin{equation*}
\begin{cases}h(x,0)=0.66-Z(x),\quad q(x,0)=0,\\q(0,t)=1.53,\quad h(25,t)=0.66,\end{cases}
\end{equation*}
are prescribed in the computational domain $[0,25]$.

\begin{figure}[ht!]
\centering
\includegraphics[width=0.45\linewidth]{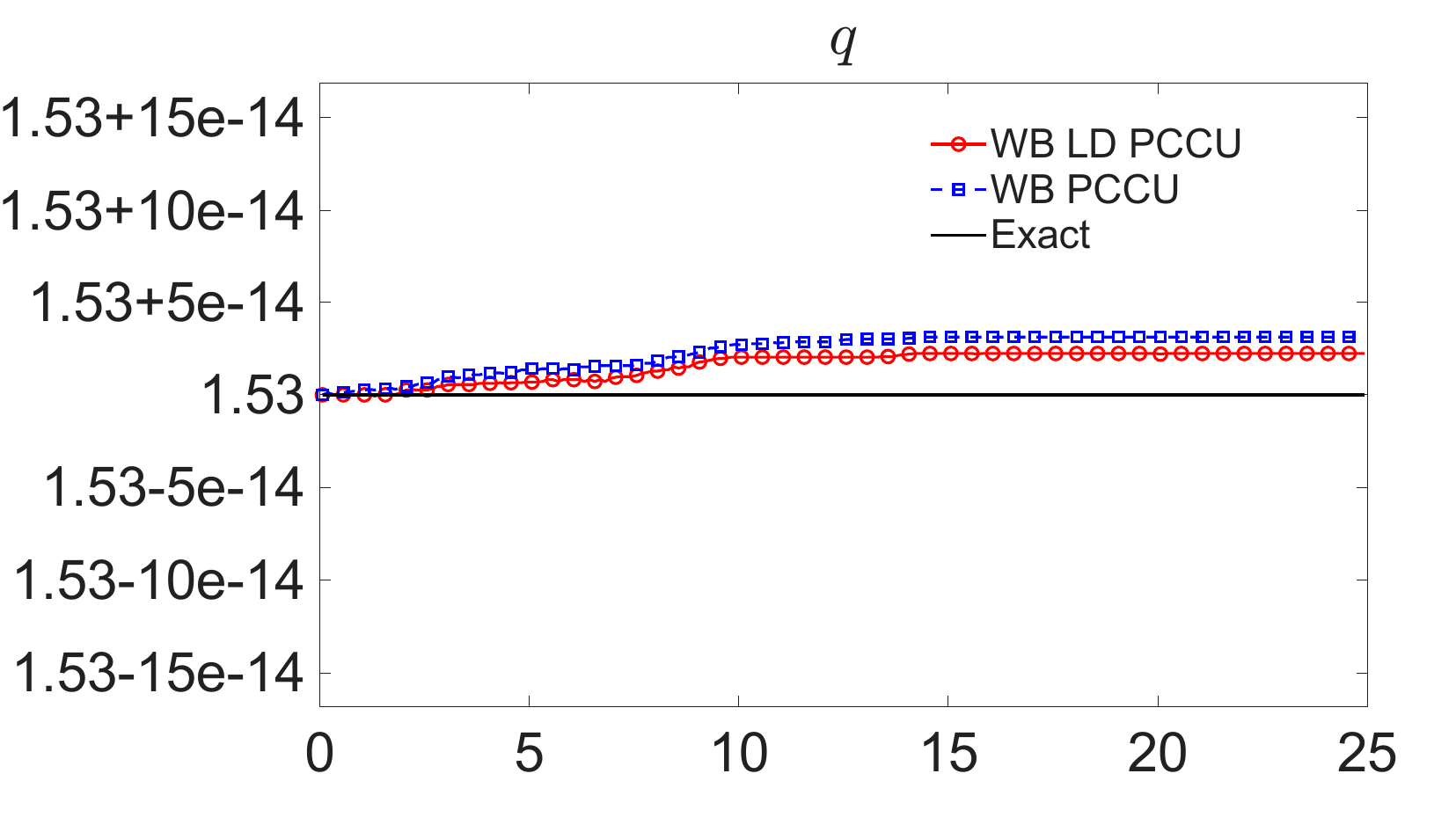}\hspace{0.0cm}
\includegraphics[width=0.45\linewidth]{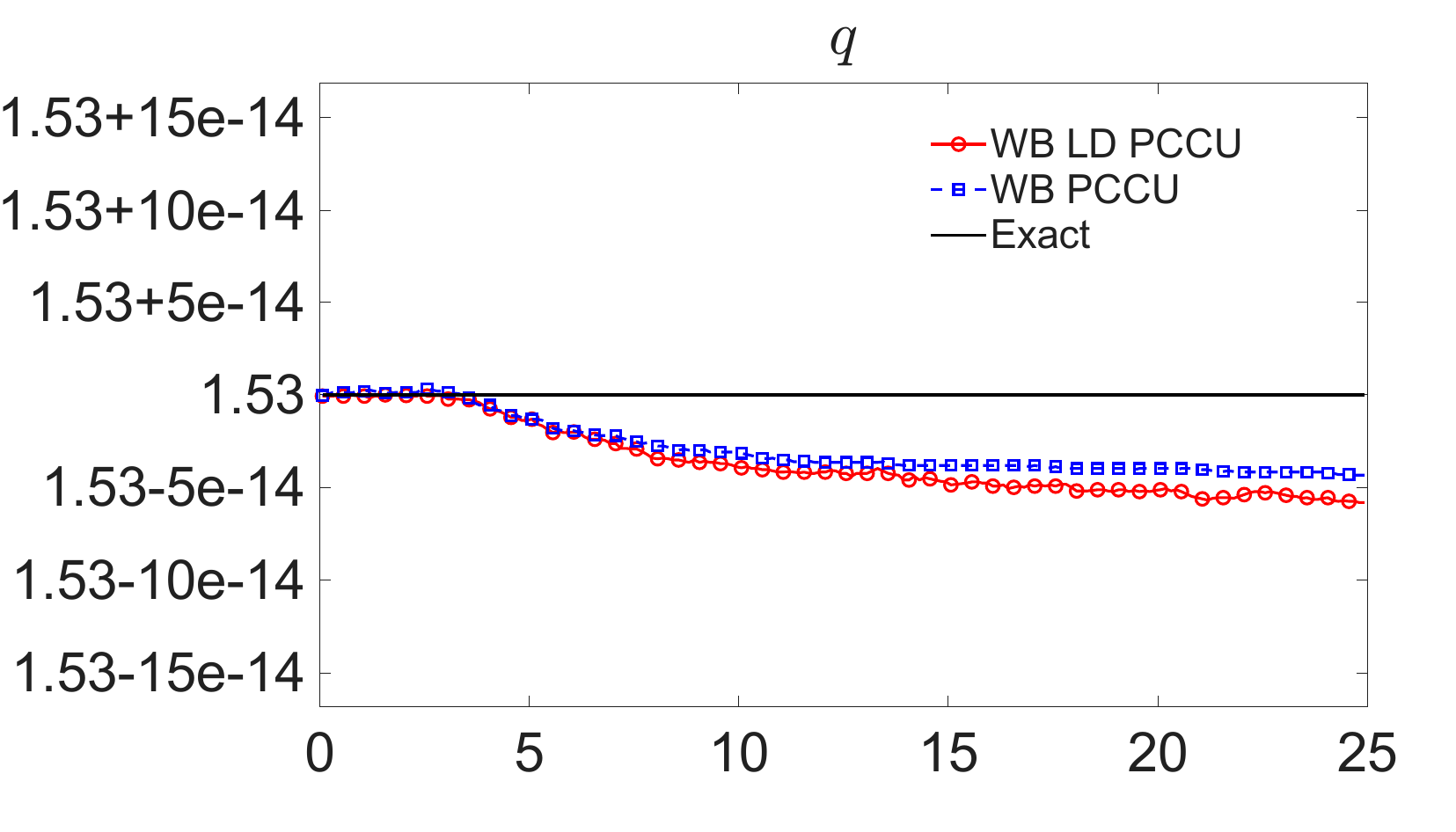}
\vskip5pt
\includegraphics[width=0.45\linewidth]{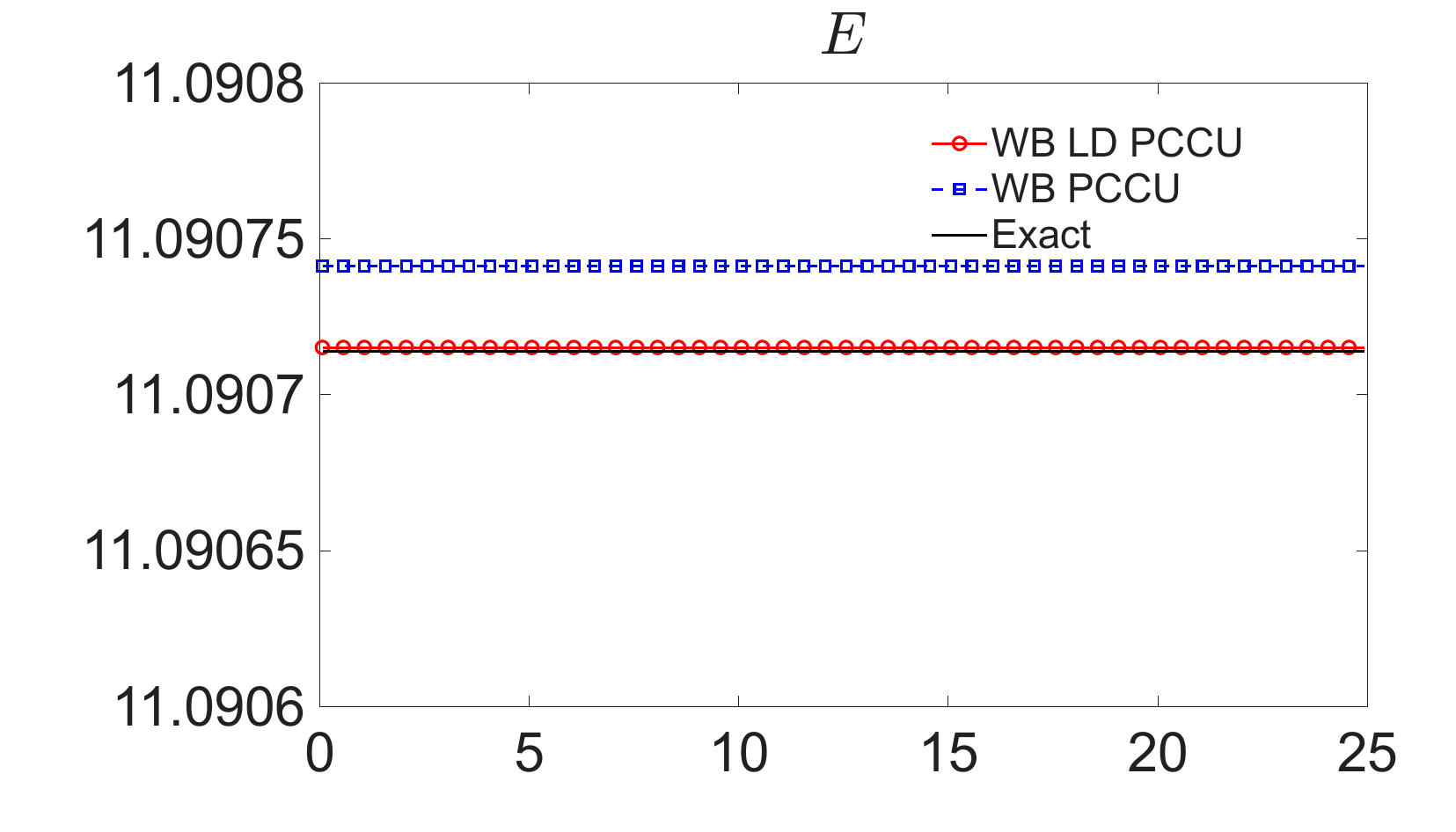}\hspace{0.0cm}
\includegraphics[width=0.45\linewidth]{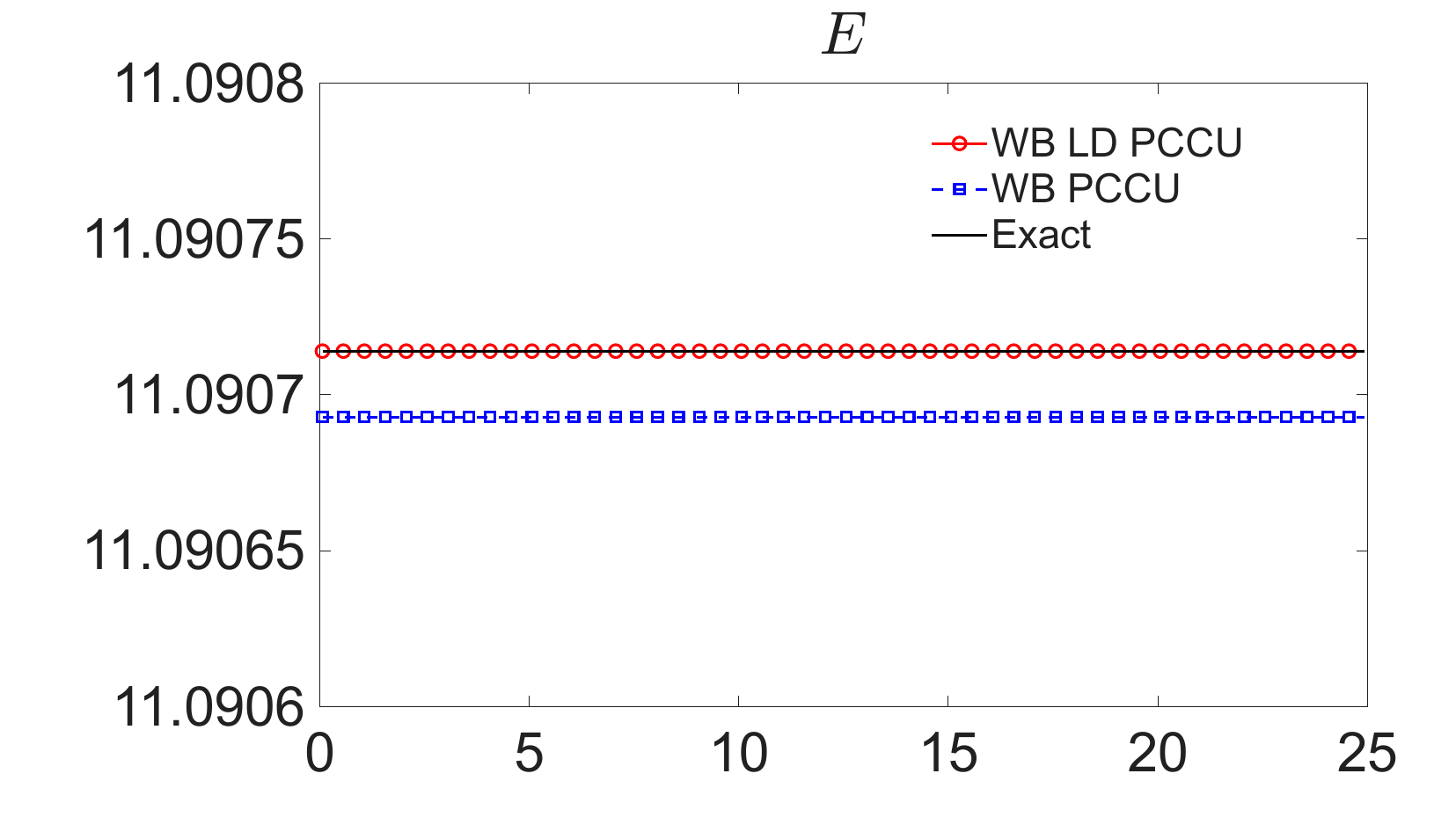}
\vskip5pt
\includegraphics[width=0.45\linewidth]{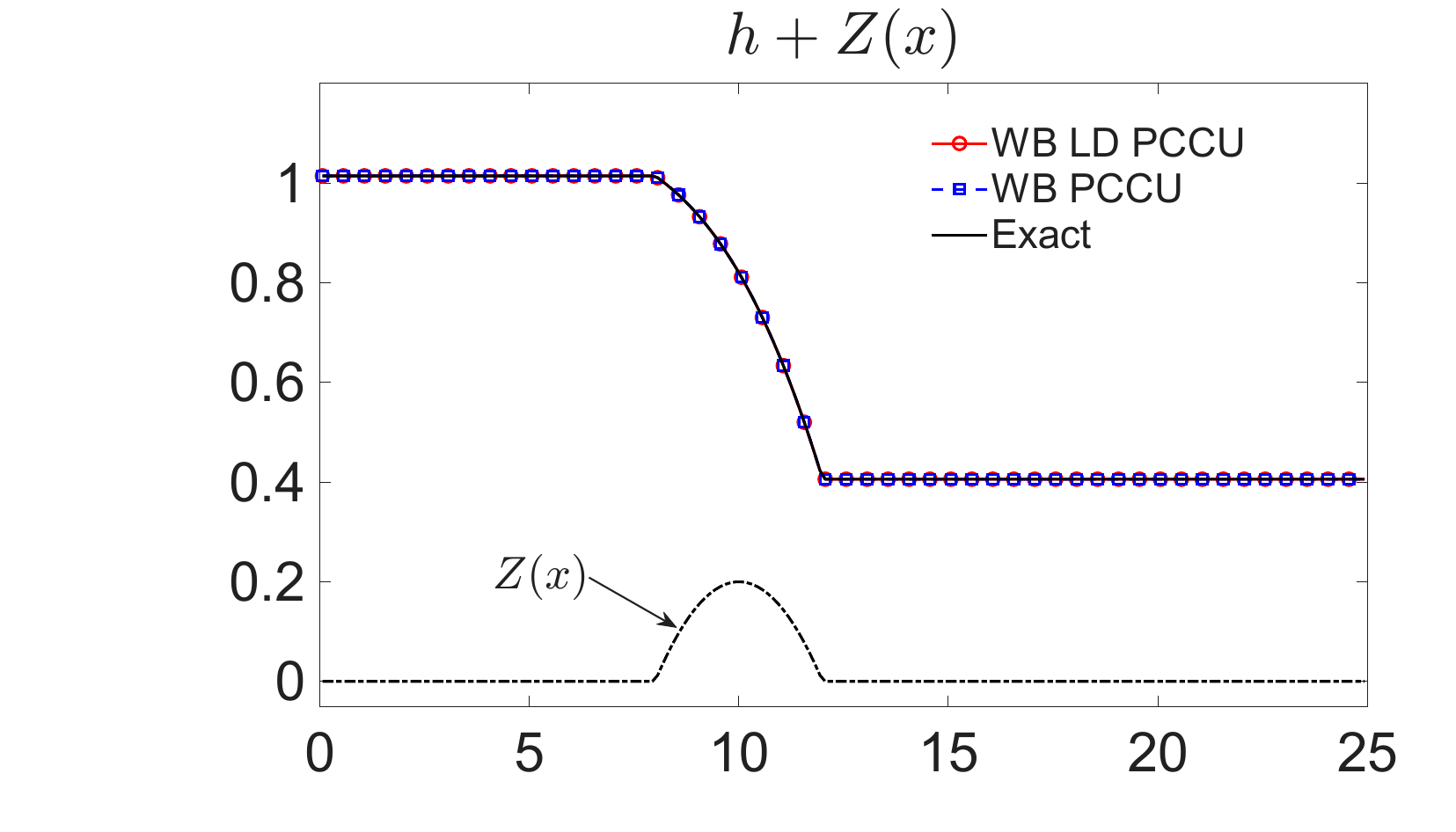}\hspace{0.0cm}
\includegraphics[width=0.45\linewidth]{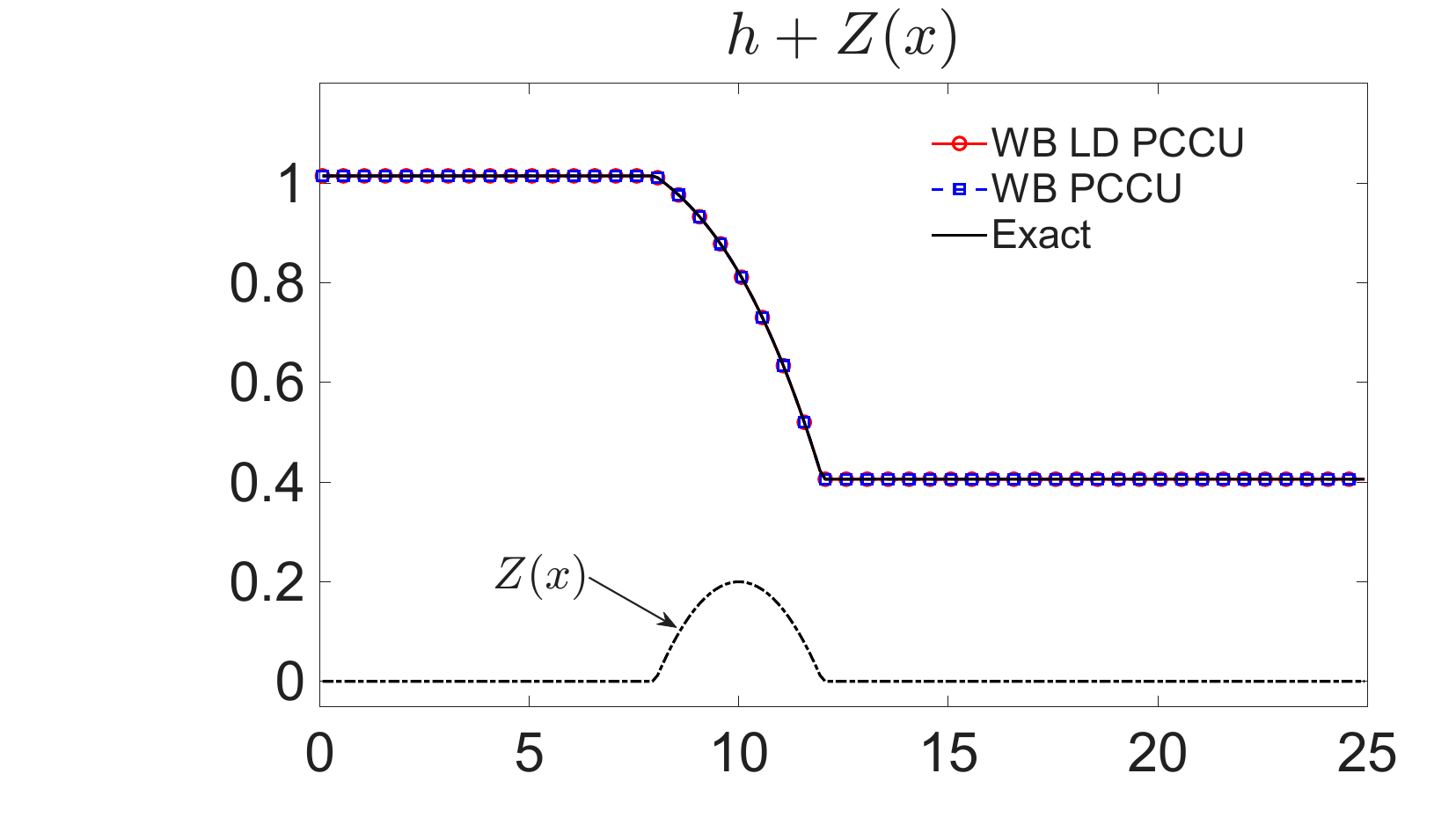}
\caption{\sf Example 4: $q$ (top row), $E$ (middle row), and $h+Z$ together with the bottom topography $Z$ (bottom row) computed by the
second- (left column) and fifth-order (right column) schemes.\label{fig73}}
\end{figure}

We compute the numerical solutions by the second- and fifth-order WB LD PCCU and WB PCCU schemes until the final time $t=500$ on a uniform
mesh with $\dx=1/8$. The obtained results are presented in Figure \ref{fig73} together with the equilibrium solution, which is given by 
\begin{equation}
q_{\rm eq}(x)\equiv1.53,\quad E_{\rm eq}(x)\equiv\frac{3}{2}(9.812\times1.53)^{\frac{2}{3}}+9.812\times0.2.
\label{7.1}
\end{equation}
The corresponding $h_{\rm eq}(x)$ are computed in a same manner introduced in \cite[Remark 4.1]{CK201614}. One can observe that all of the
studied schemes reach their discrete steady states. Notice that $q_{\rm eq}$ is recovered within machine error by all of the studied
schemes, while $E_{\rm eq}$ is captured more accurately by the proposed WB LD PCCU schemes.

\begin{figure}[ht!]
\centering
\includegraphics[width=0.35\linewidth]{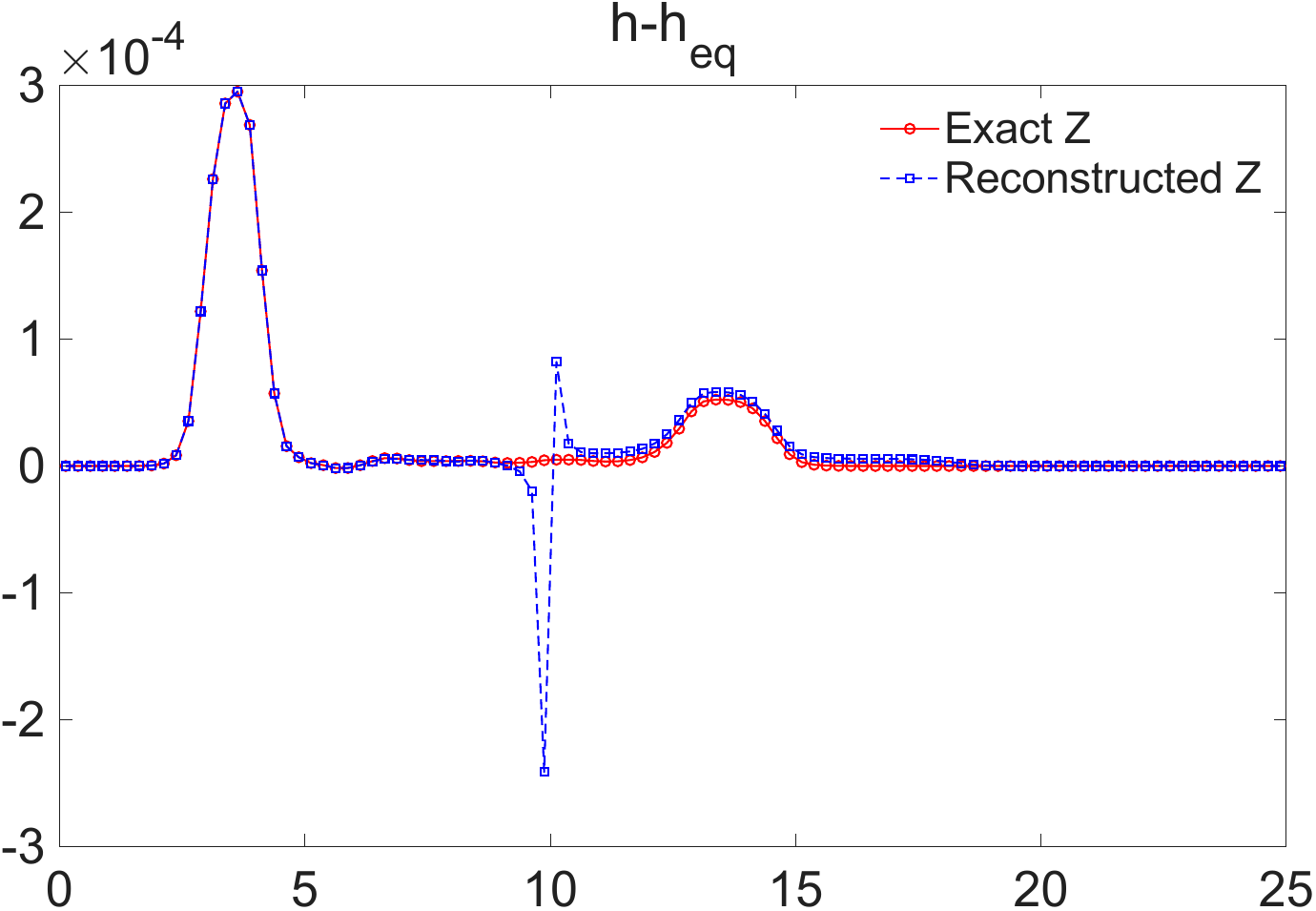}
\caption{\sf Example 4: The difference $h(x,1.5)-h_{\rm eq}(x)$.\label{fig74}}
\end{figure}

We also test the ability of the second-order WB LD PCCU scheme to capture small perturbations of the steady states \eref{7.1}. An additional
goal of this test is to demonstrate the importance of using the exact values of $Z$ given by \eref{6.1}. The initial data are
$$
h(x,0)=h_{\rm eq}(x)+\left\{\begin{aligned}&0.001,&&x\in[5.75,6.25],\\&0,&&\mbox{otherwise},\end{aligned}\right.\qquad q(x,0)=q_{\rm eq}(x).
$$
We compute the solutions by the WB LD PCCU scheme equipped with either exact cell interface values of $Z$ or the reconstructed one-sided
cell interface values of $Z$ until the final times $t=1.5$ on a uniform mesh with $\dx=1/4$. The obtained results, reported in Figure
\ref{fig74}, clearly show that using the piecewise linear reconstruction of $Z$ leads to severe oscillations around $x=10$. In fact, in this
case, $Z^\pm_\jph$ at $x_\jph=10$ will be $0.2-0.0125(\dx)^2$ rather than $0.2$. Hence, computing $h^\pm_\jph$ according to \S\ref{sec61}
results in ${\rm Fr}^+_\jph<1$ and ${\rm Fr}^-_\jph>1$ at $x_\jph=10$: this corresponds to a nonphysical steady state, which is not
preserved by the WB LD PCCU scheme.

\subsubsection*{Example 5 (Transcritical Flow with a Steady Shock)}
In this example also taken from \cite{CK201614,V1999497,CKLX202292}, we test the convergence of transcritical flow with a steady shock over
the following discontinuous bottom topography:
\begin{equation*}
Z(x)=\begin{cases}0.2&\mbox{if }8\le x\le12,\\0&\mbox{otherwise.}\end{cases}
\end{equation*}
The initial and boundary conditions given by
\begin{equation*}
\begin{cases}h(x,0)=0.33-Z(x),\quad q(x,0)\equiv0,\\q(0,t)=0.18,\quad h(25,t)=0.33.\end{cases}
\end{equation*}
are prescribed in the computational domain $[0,25]$.

\begin{figure}[ht!]
\centering
\includegraphics[width=0.35\linewidth]{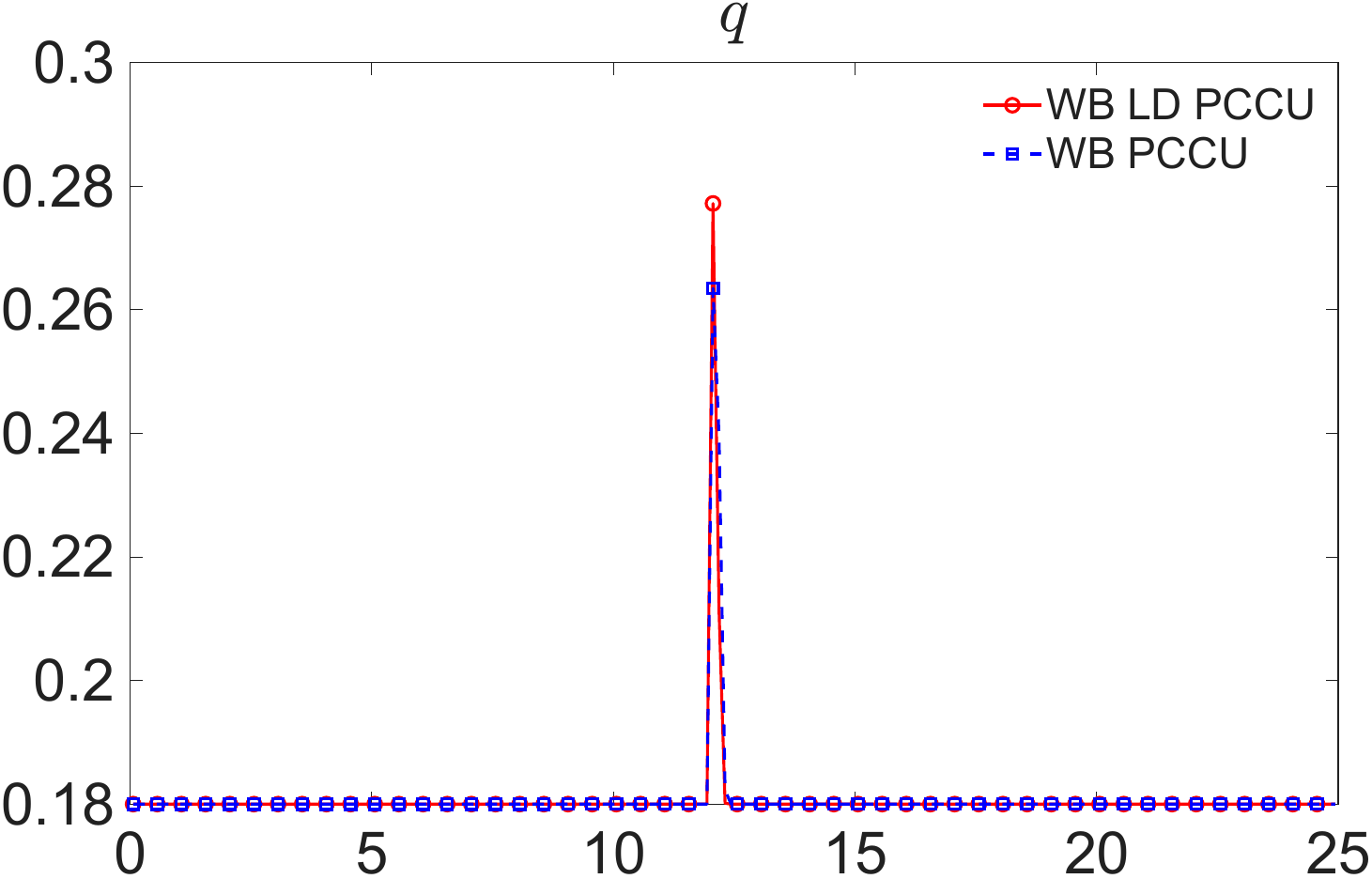}\hspace*{1.0cm}
\includegraphics[width=0.35\linewidth]{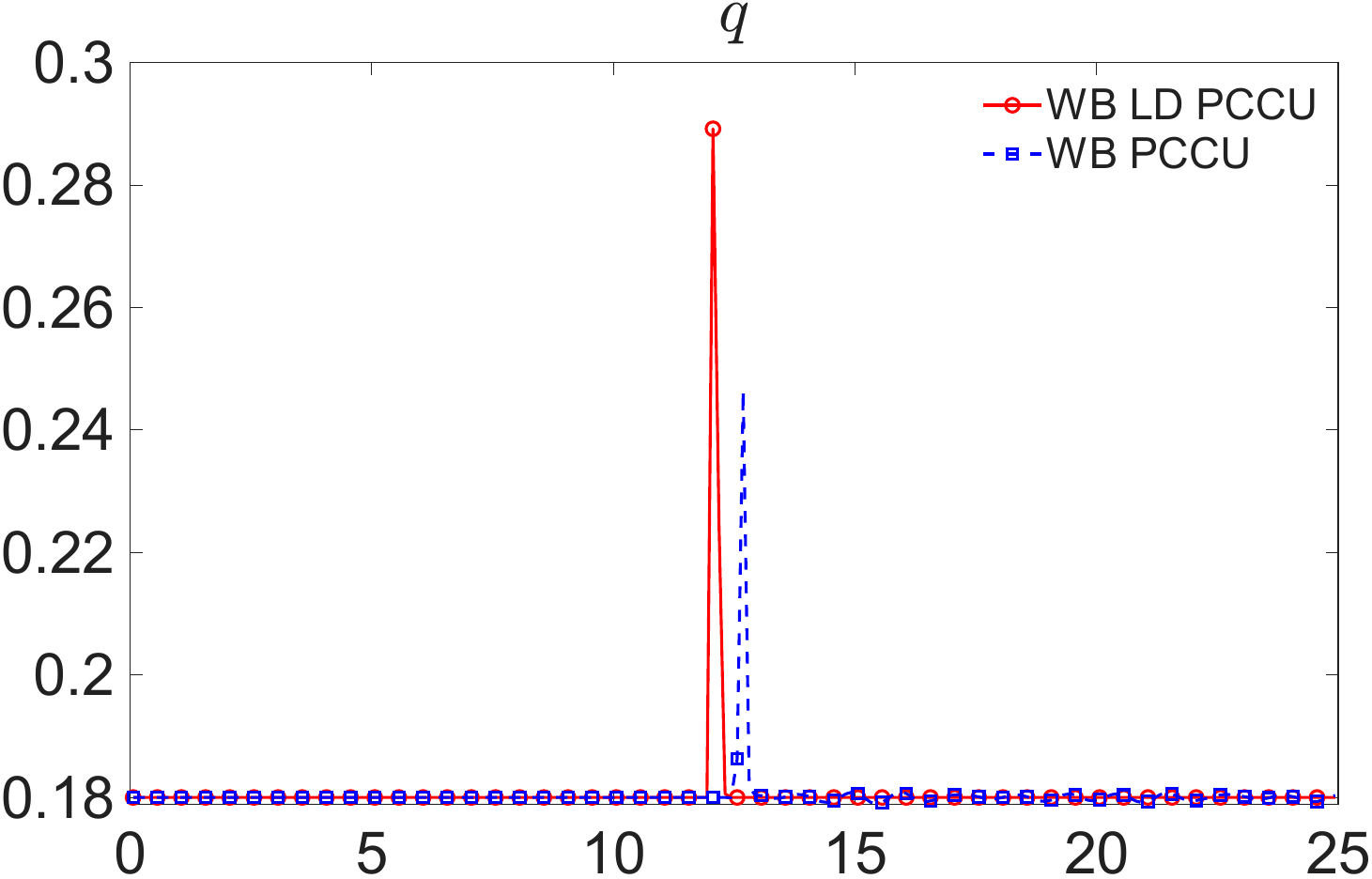}
\vskip8pt
\includegraphics[width=0.35\linewidth]{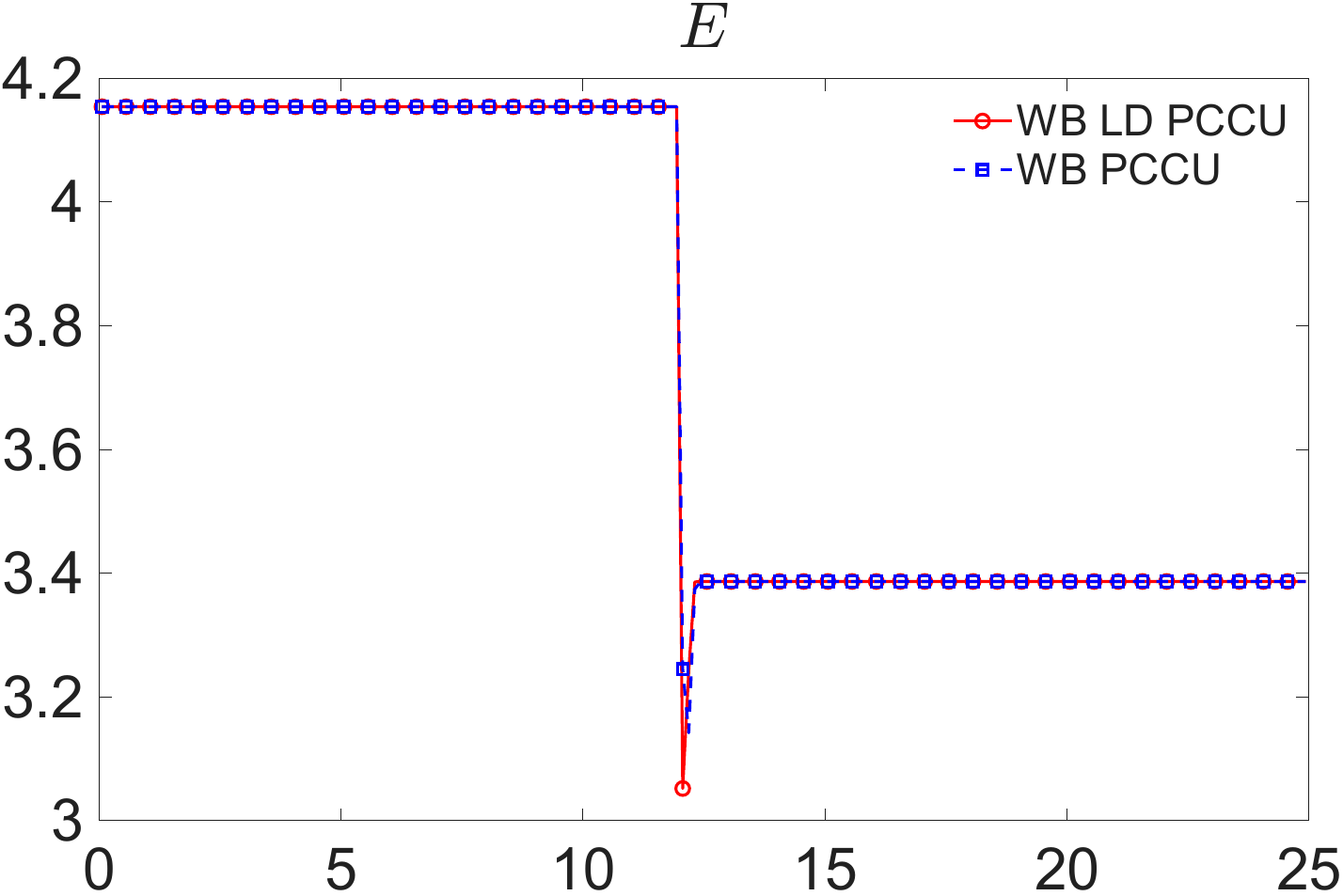}\hspace*{1.0cm}
\includegraphics[width=0.35\linewidth]{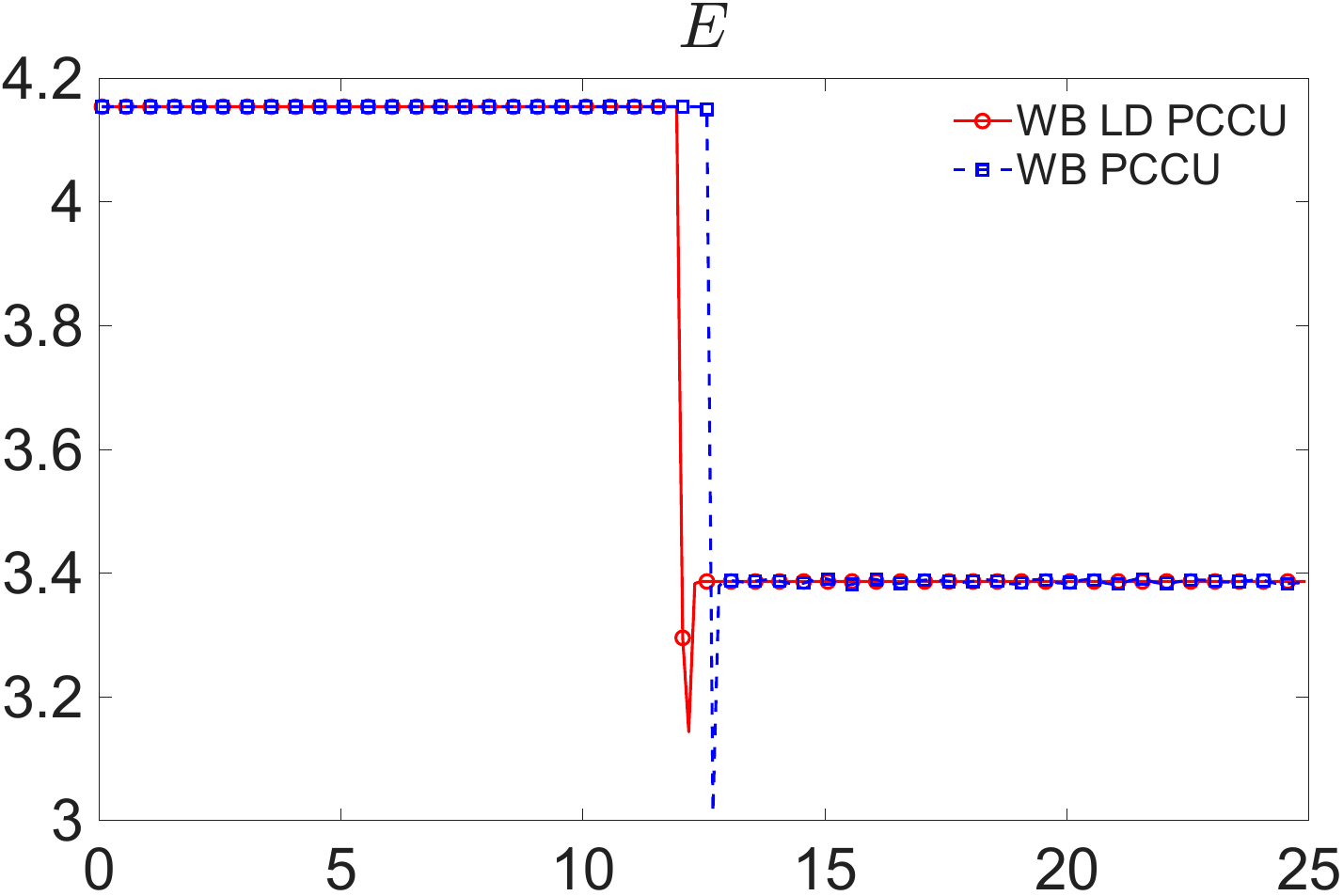}
\vskip8pt
\includegraphics[width=0.35\linewidth]{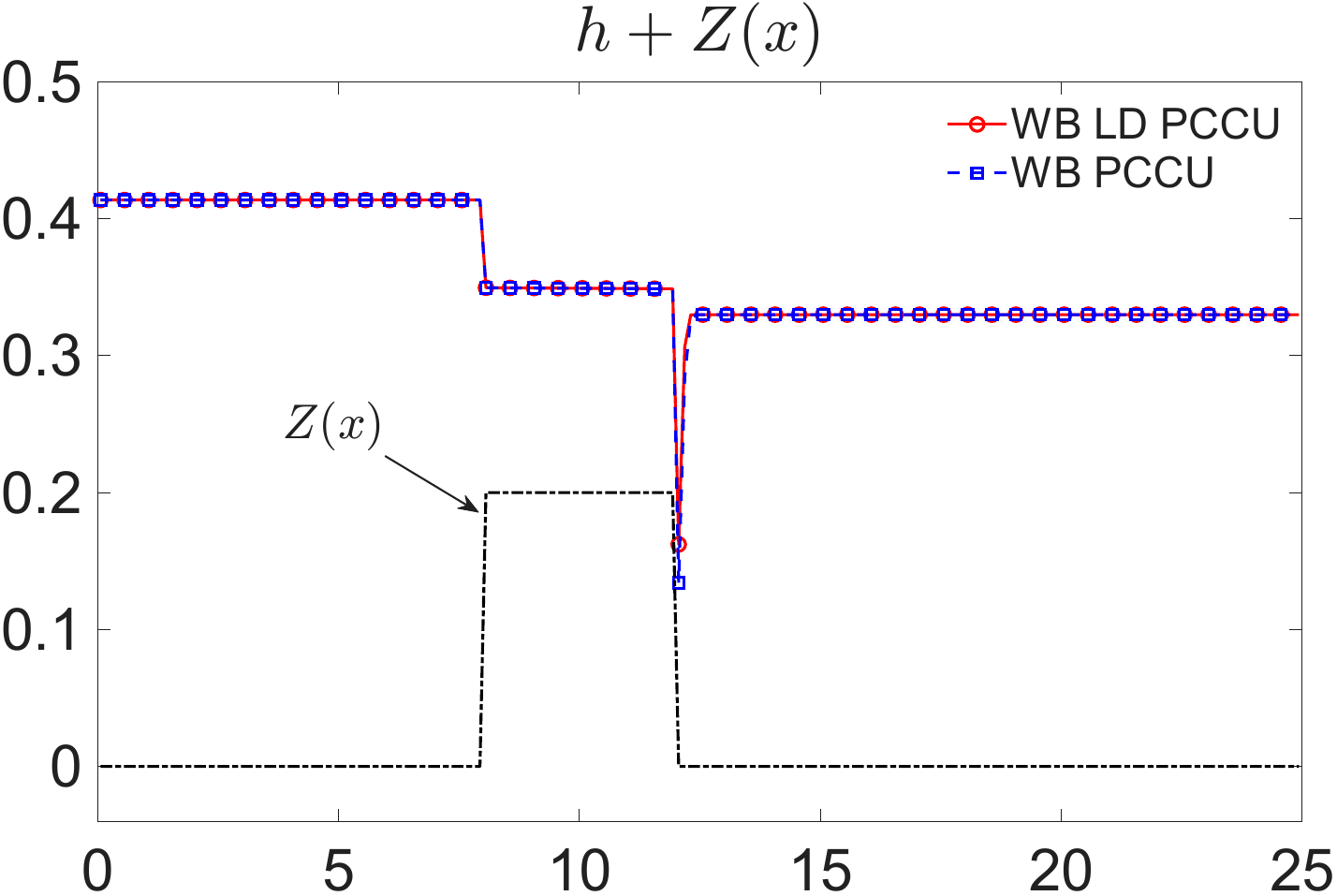}\hspace*{1.0cm}
\includegraphics[width=0.35\linewidth]{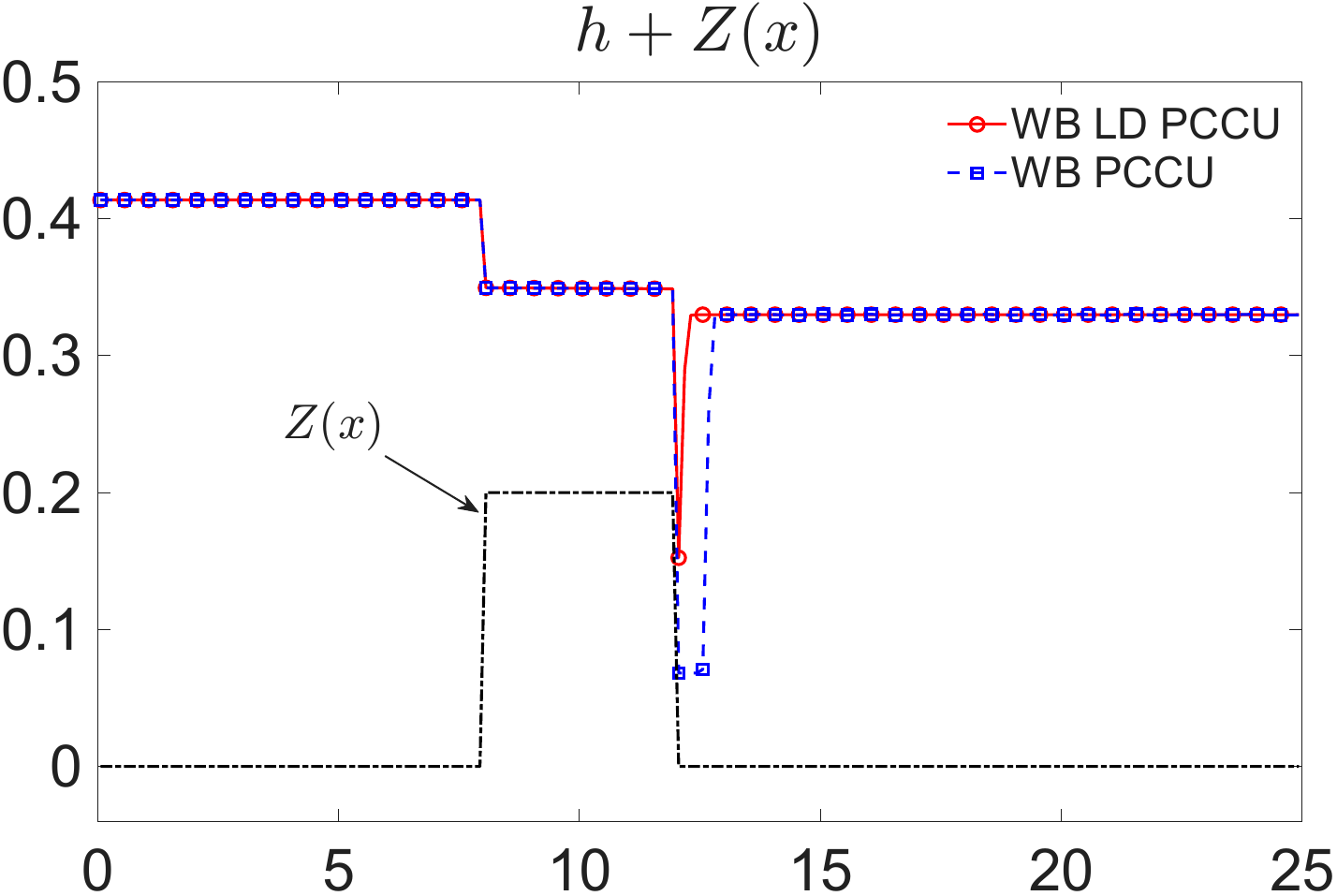}
\caption{\sf Example 5: $q$ (top row), $E$ (middle row), and $h+Z$ together with the bottom topography $Z$ (bottom row) computed by the
second- (left column) and fifth-order (right column) schemes.\label{fig75}}
\end{figure}

We compute the numerical solutions by the second- and fifth-order WB LD PCCU and WB PCCU schemes until the final time $t=500$ on a uniform
mesh with $\dx=1/8$. The obtained solutions are presented in Figure \ref{fig75}. One can observe that the two second-order schemes produce
similar solutions. However, the fifth-order WB PCCU scheme produces an incorrect structure near the downstream edge of the hump at $x=12$.

\bibliographystyle{siamnodash}
\bibliography{Reference_LDCU_balance_law}

\end{document}